%% file: ex_article.tex
\documentclass[hidelinks,onefignum,onetabnum]{siamart251216}

\input{ex_shared}

\ifpdf
\hypersetup{
  pdftitle={Structure-exploiting dynamical tensor-parametric methods for evolutionary PDEs},
  pdfauthor={T. Kao, H. Zhang, L. Zhang, and S. Zhang}
}
\fi


\begin{document}

\maketitle

\begin{abstract}
Dynamical parametric methods approximate solutions of evolutionary PDEs by trajectories on parametric manifolds, with dynamics governed by the Dirac--Frenkel variational principle. Advancing the resulting projected equations raises three computational questions: how to solve the Gram systems efficiently, how to initialize the parameters, and how to evaluate nonlocal terms in separated form. We address these questions within a common framework for tensor-parametric evolution. (i) We introduce the canonical tensorial model and prove a dimension-independent low-rank theorem for the off-diagonal blocks of its tangent Gram matrix. Guided by this structure, we develop block-structured sketches for SVD-free Nyström preconditioning of the Gram system. (ii) We use the Dirac--Frenkel projection defect to guide initialization, which reduces the short-time relative $L^2$ error from $5.2\times10^{-4}$ to $1.1\times10^{-7}$ at comparable initial fitting accuracy in the Burgers test. (iii) We construct rank-controlled, variable-separated approximations of inverse elliptic operators and apply this approach to the Vlasov--Poisson system. Numerical experiments, including Gram solver benchmarks, the 2D Burgers equation, and the 2D2V Vlasov--Poisson system, demonstrate the efficiency and robustness of the proposed framework. In the 2D2V weak Landau damping test, the method reproduces the main peaks and decay trend of the electric-field energy and the terminal velocity profile of a semi-Lagrangian discontinuous Galerkin reference, with maximum relative drifts in mass and total energy of $1.13\times10^{-6}$ and $1.87\times10^{-5}$, respectively.
\end{abstract}

\begin{keywords}
Dirac--Frenkel variational principle, Dynamical low-rank approximation, Tensor neural networks, Vlasov--Poisson equation, Nystr\"om preconditioning
\end{keywords}

\begin{MSCcodes}
65M22, 65F08, 65F10, 35Q83, 15A69
\end{MSCcodes}

\section{Introduction}

We consider the numerical solution of evolutionary partial differential equations (PDEs) of the form
\begin{equation*}
    \frac{\partial u}{\partial t} = \mathcal{N}(u), \quad u(\cdot, 0) = u_0,
\end{equation*}
on a spatial domain $\Omega \subseteq \mathbb{R}^d$. Dynamical parametric methods approximate the solution by a trajectory $t \mapsto \Phi(\cdot, \theta(t))$ on a parametric manifold $\mathcal{M}$, where the parameter dynamics are determined by the Dirac--Frenkel variational principle \cite{falco2019dirac}: at each time, the vector field $\mathcal{N}$ is projected onto the tangent space of $\mathcal{M}$ at the current approximation. The resulting parameter dynamics is an implicit system of ordinary differential equations (ODEs) whose coefficient matrix is the Gram matrix of the tangent basis; for the overparameterized models used in practice, this matrix is large and ill-conditioned, and the projection defect controls the instantaneous approximation error of the dynamics. 
The goal of this work is to exploit tensor structure to reduce the cost of the Gram solves, to improve the initialization, and to extend the admissible operators to nonlocal terms, thereby broadening the applicability of dynamical parametric methods.

A classical instance is the dynamical low-rank approximation (DLRA) introduced by Koch and Lubich \cite{koch2007dynamical}, in which $\mathcal{M}$ is the manifold of matrices or tensors of fixed rank and the tangent-space projection yields evolution equations for the low-rank factors. Robust time integrators, most notably the projector-splitting scheme \cite{lubich2014projector}, have been developed and applied to kinetic equations ~\cite{wang2026dynamical} such as the Vlasov--Poisson system \cite{einkemmer2018lowrank,uschmajew2024dynamical}; we refer to \cite{einkemmer2025review} for a recent review of low-rank methods for time-dependent kinetic simulations. In these approaches, once the spatial discretization is fixed, each low-rank factor is represented as a linear combination of prescribed basis functions, with coefficients that evolve in time.

When the focus turns to nonlinear parametrizations, such as deep neural networks, the Dirac--Frenkel principle yields dynamics in which the features themselves can evolve.
Dynamical formulations advance the parameters along the time direction; representative examples include the Neural Galerkin schemes \cite{BRUNA2024112588,NEURIPS2023_0cb310ed} and their extensions incorporating conserved quantities \cite{schwerdtner2024nonlinear,anderson2022evolution}, the evolutional deep neural network \cite{PhysRevE.104.045303, kast2023positional}, and variational time-stepping schemes that exploit the function-space geometry of the problem \cite{Muller2023achieving, chen2024teng, HaoWangXuYang2026, pmlr-v235-muller24d}. On the theoretical side, the well-posedness of regularized projected dynamics and a posteriori error bounds have been established in \cite{feischl2024regularized,lubich2025regularized}, sequential-in-time training has been analyzed in \cite{zhang2025sequential}, and inertia terms have been proposed to regularize parameter evolution under redundant parametrizations \cite{raviola2026inertia}.

A further obstacle in high dimensions is the evaluation of the inner products defining the Gram matrix and the right-hand side of the parameter dynamics. The tensor neural network (TNN) architecture \cite{wang2023tensor,liao2022solving} parametrizes a multivariate function as a sum of products of one-dimensional sub-network outputs, so that all high-dimensional integrals reduce to one-dimensional quadratures \cite{wang2023tensorSolving}. Building on this structure, the partial evolutionary tensor neural networks (pETNNs) proposed in \cite{kao2025petnns} integrate TNNs with Dirac--Frenkel evolution and partial parameter updates.

In this paper, we focus on three structural questions that arise in projected tensor-parametric dynamics. First, what low-rank structure is present in the tangent Gram matrix, and how can it guide the construction of a preconditioner? 
Second, among parameter choices that fit the initial condition equally well, how can we favor those that better represent the initial PDE dynamics? Third, how can a nonlocal elliptic inverse be applied without destroying variable separation?

To address these questions, we make the following contributions.
\begin{enumerate}
\item We introduce the canonical tensorial model (CTM), which separates the rank index from a shared one-dimensional feature map. 
Theorem~\ref{thm:lowrank} gives an exact column-space characterization and the bound $\operatorname{rank}(G_{ij})\le np$ for $i\ne j$.  

Guided by this result, we develop two efficient block-structured Nyström PCG variants that build on an SVD-free reformulation of the global method. At the same total sketch rank, both block variants reduce the setup cost relative to the global formulation.
\item We formulate the initial Dirac--Frenkel projection defect and derive a computable residual using a regularized tangent velocity. A short-time expansion links this residual to the first-order term in the evolution error. We therefore use the residual as a complementary criterion to favor parameter choices that better capture the initial dynamics.

\item Building on a classical approximation of the inverse Laplacian by a sum of separable heat operators, we develop a rank-controlled approximation to the solution of the mean-zero periodic Poisson problem. Moreover, Theorem~\ref{prop:1} gives separate estimates for the exponential-sum and Fourier truncation errors. We incorporate this construction into the tensor-parametric evolution to compute the self-consistent electric field in a $2$D$2$V Vlasov--Poisson simulation.
\end{enumerate}

In Section~\ref{sec:Num_Exp}, we compare the convergence of the global and block-structured Nystr\"om preconditioners on Gram systems from transport and Navier--Stokes equations, using unpreconditioned CG as a baseline. Overall, both block variants are competitive with the global one, and Block-Range often converges in fewer iterations.
For the two-dimensional viscous Burgers equation, incorporating the projection defect alongside parameter regularization reduces the short-time solution error at comparable initial fitting accuracy.
With this initialization, the relative $L^2$ error remains below $10^{-6}$ at the final time $T=4$.
For the 2D2V Vlasov--Poisson system, we use the rank-controlled Poisson solver to compute the self-consistent electric field in separated form, and the resulting simulation captures the characteristic decay of the electric-field energy in weak Landau damping.

The rest of the paper is organized as follows. Section~\ref{sec:review} reviews the dynamical parametric method and discusses the limitations that motivate this work. Section~\ref{sec:CTM} analyzes the block structure of the CTM-induced Gram matrix, and develops the Nystr\"om-preconditioned conjugate gradient solver. Section~\ref{sec:ini} addresses the initial-value selection problem and proposes the defect-guided initialization. Section~\ref{sec:VP} extends the admissible operators to inverse elliptic operators and applies the resulting method to the Vlasov--Poisson equation. Concluding remarks are collected in Section~\ref{sec:conclusion}.

\section{Projected tensor-parametric dynamics} \label{sec:review}

This section reviews the projected tensor-parametric dynamics framework and discusses its limitations, serving as both preliminary background and motivation for our work. As a dynamical parametric method for evolutionary PDEs, the framework aims to solve
\begin{equation}\label{eq:PDEs}
  \frac{\partial u}{\partial t} - \mathcal{N}(u) = 0, \quad u(\bm{x}, t=0) = u_0(\bm{x}), \quad (\bm{x},t) \in \Omega \times [0, T].
\end{equation}
Here $\Omega\subseteq\mathbb{R}^d$ is the spatial domain, $T$ the final time, $u$ the scalar state, and $\mathcal{N}$ the evolution operator.
The solution $u$ is then approximated by a nonlinear parameterization $\hat{u}:= \Phi(\bm{x},\theta(t)) \in L^{2}(\Omega)$ with time-dependent parameters $\theta(t)$. At each time, the Dirac--Frenkel variational principle projects the PDE vector field $\mathcal{N}(\hat{u})$ onto the tangent space $T_{\hat{u}}\mathcal{M}$. The parameter velocity $\dot{\theta}(t)$ determines the time derivative through $\frac{\partial}{\partial t}\hat{u} = \nabla_\theta\Phi\cdot\dot\theta$ and is obtained from
\begin{equation}\label{eq:DF}
 \dot{\theta}(t) = \arg\min_{\gamma} \mathcal{L}({\theta}(t), \gamma), \quad  \mathcal{L}({\theta}(t), \gamma) := \frac{1}{2}\int_{\Omega}\left|\nabla_{\theta}\Phi\cdot \gamma-\mathcal{N}(\hat{u})\right|^2 \td \bm{x},
\end{equation}
where the minimal value $\mathcal{L}(\theta(t),\gamma_{\mathrm{opt}})$ measures the projection defect (i.e., the capacity of the tangent space to accommodate the true dynamics). According to the first-order optimality condition, $\gamma_{\mathrm{opt}}$ satisfies the following linear system
\begin{equation}\label{eq:normal}
 G(\theta) \gamma_{\mathrm{opt}} = \int_{\Omega} \mathcal{N}(\hat{u}) \nabla_{\theta}\Phi \td \bm{x}, \quad G(\theta):= \left(\int_{\Omega} \nabla_{\theta}\Phi \nabla^{\top}_{\theta}\Phi \td \bm{x}\right).
\end{equation}
We refer to the coefficient matrix $G(\theta)$ as the Gram matrix associated with the parametrization $\Phi(\bm{x}, \theta)$, which is often ill-conditioned due to overparameterization \cite{watanabe2009algebraic}. Numerically, $\theta(t)$ is computed by solving the regularized ODE system
\begin{equation}\label{eq:ODE}
    (G(\theta)+\lambda I)\dot{\theta} = \int_{\Omega} \mathcal{N}(\hat{u}) \nabla_{\theta}\Phi \td \bm{x}, \quad \theta(0) = \theta_0, \quad \lambda>0.
\end{equation}
The entries of $G(\theta)$ are $\langle \partial_{w_i}\Phi, \partial_{w_j}\Phi \rangle_{L^2(\Omega)}$, where $w_i, w_j$ denote the $i$th and $j$th components of $\theta$, respectively.

In \eqref{eq:ODE}, the Gram matrix $G(\theta)$ is the pullback of the $L^2(\Omega)$ inner product under $\Phi$; it is a Riemannian metric wherever $D_\theta\Phi$ is injective. The right-hand side of \eqref{eq:ODE} contains the inner products of $\mathcal N(\hat u)$ with the tangent vectors. We view \eqref{eq:ODE} both \emph{statically}, as a linear system for $\dot{\theta}$ at each time step, and \emph{dynamically}, as an evolution equation for $\theta(t)$ whose behavior depends on $\theta_0$.

The initial value $\theta_0$ is determined by fitting the initial condition of the PDE, e.g.,
\begin{equation}\label{eq:LS_ini}
    \theta_0 = \arg\min_{\theta} \frac{1}{2} \int_{\Omega} |u_{0}(\bm{x}) - \hat{u}(\bm{x}, \theta)|^2 \td \bm{x}. 
\end{equation}
To reduce the computational cost of the numerical integration involved in updating the Gram matrix in high-dimensional settings, we parameterize $\hat{u}$ using the canonical tensorial model (CTM), which serves as a  pipeline for generating variable-separated parameterizations from any preferable one-dimensional function class.

Let $\mathcal{H}:=\{h(\cdot; \beta): \mathbb{R}\rightarrow \mathbb{R}^{n}\}$ denote a parametric vector-valued hypothesis function class mapping \emph{one-dimensional} inputs to an $n$-dimensional feature space, where $\beta$ collects the trainable nonlinear parameters and the hyperparameter $n\in \mathbb{N}$ is chosen prior to all trainable parameters. We write
\begin{equation}\label{eq:hyp}
    h(x;\beta) = (h_{1}(x;\beta), \dots, h_{n}(x; \beta)).
\end{equation}
For a $d$-dimensional spatial variable $\bm{x} = (x_1, \dots, x_{d}) \in \mathbb{R}^{d}$, the corresponding rank-$p$ CTM is defined as
\begin{equation}\label{eq:CTM}
    \Phi(\bm{x}; \bm{\alpha}, \bm{\beta}) := \sum_{j=1}^{p} \prod_{i=1}^{d} \varphi_{ij}(x_{i}; \alpha_i, \beta_{i}), \quad 
    \varphi_{ij}(x_{i}; \alpha_i, \beta_{i}) = \sum_{k=1}^{n_i} \alpha_{ijk} h_{k}(x_{i}; \beta_{i}),
\end{equation}
where $1\leq n_i \leq n$. For simplicity, we take $n_i=n$ for all $i$ in all subsequent discussions unless otherwise specified. In other words, each dimension of $\bm{x}$ is assigned to a vector-valued function $h(x_i; \beta_i)\in \mathcal{H}$. Moreover, $\varphi_{ij}(x_{i})$ in \eqref{eq:CTM} is a linear superposition of the $n$ entries of $h(x_i;\beta_i)$ with coefficients $\{\alpha_{ijk}\}_{k=1}^{n}$. Then, the CTM in \eqref{eq:CTM} is a sum of $p$ variable-separated functions, i.e., a continuous analogue of the canonical polyadic decomposition. On a product domain with the usual Lebesgue measure, the CTM structure reduces each Gram matrix entry to a sum of products of one-dimensional integrals. The same reduction applies to the right-hand side when the PDE vector field admits a separated representation. The supplementary material provides a TNN example in Section~\ref{app:TNN} and an approximation result in Section~\ref{app:CTM}.

Projected tensor-parametric dynamics combine variable-separated representations with the Dirac--Frenkel principle to approximate high-dimensional PDE solutions, but still face a number of critical limitations in practice.

\begin{enumerate}
  \item Although CTM separability reduces the cost of integration, the Gram system in \eqref{eq:ODE} can remain large and ill-conditioned. Its block structure must therefore be exploited in the linear solve.
  \item Overparameterization can produce different $\theta_0$ with comparable fits to $u_0$ but different projection defects and short-time behavior. This motivates using the defect to guide initialization.
  \item Efficient evaluation of the right-hand side requires $\mathcal N(\hat u)$ to have a tractable separated representation. For nonlocal terms involving $(-\Delta)^{-1}$, this requires a rank-controlled approximation.
\end{enumerate}

These limitations motivate the methods developed in the next three sections. We begin with the Gram system in \eqref{eq:ODE}, which must be solved at every evaluation of the parameter velocity.

\section{The Nystr\"om Preconditioner for the CTM-Induced Gram Matrix} \label{sec:CTM}

In this section, we revisit the Gram matrix $G(\theta)$ associated with the CTMs and reveal its block structure. 
Starting from the SVD-free Nystr\"om preconditioner, we construct two block variants, Block-Raw and Block-Range, whose block-diagonal test matrices reduce the cost of forming the matrix sketch at a fixed total sketch rank.

\subsection{The low-rank structure of the off-diagonal blocks of the Gram matrices} \label{subsec:lowrank}

In \eqref{eq:CTM}, the CTM formulation splits the trainable parameters into linear ($\bm{\alpha}$) and nonlinear $(\bm{\beta})$ ones. In this section, we focus on the Gram matrix $G(\bm{\theta})$ in \eqref{eq:ODE} subject to CTMs with $\bm{\theta} = \{ \bm{\alpha}, \bm{\beta}\}$. Let $\theta_i = (\vectorize(\alpha_i), \vectorize(\beta_i))$ denote the parameters in $\bm{\theta}$ related to input $x_i$. Then, the Gram matrix has the natural $d\times d$ block structure
\begin{equation}\label{eq:gram}
  G(\bm{\theta})=(G_{ij})_{1\le i,j\le d},
  \quad
  G_{ij}= \int_{\Omega} \nabla_{\theta_i} \Phi(\bm{x})   \nabla^{\top}_{\theta_j} \Phi(\bm{x}) \td \bm{x},
\end{equation}
where $G_{ii}$ are the diagonal blocks and $G_{ij}$ with $i\neq j$ are the off-diagonal blocks.

As a classical paradigm in numerical linear algebra for exploiting structure to achieve acceleration, the low-rank structure of off-diagonal blocks substantially improves the convergence of the Preconditioned Conjugate Gradient (PCG) method when solving large-scale linear systems, as it enables the construction of a near-exact block-diagonal preconditioner that reduces the problem to a low-rank correction; see, e.g., \cite[Chapter 6]{JinWei2004}. We first demonstrate the low-rank structure of the off-diagonal blocks of the Gram matrix in \eqref{eq:gram}, and subsequently develop a preconditioning scheme that exploits this structure.

Consider a Gram block $G_{ij}$ defined in \eqref{eq:gram}. Its column space $\mathcal{R}(G_{ij})$ is given by
\begin{equation*}
    \mathcal{R}(G_{ij}) = \spa\{\col_{w}(G_{ij}) : w \in \theta_j \}, \quad \col_{w}(G_{ij}) = \int_{\Omega}  \nabla_{\theta_i} \Phi(\bm{x}) \; \frac{\partial \Phi(\bm{x})}{\partial w}   \td \bm{x},
\end{equation*}
where $\col_{w}(G_{ij})$ denotes the column of $G_{ij}$ indexed by the parameter $w$, and ``$w \in \theta_j$'' means that $w$ ranges over the entries of the parameter vector $\theta_j$. We further define
\begin{equation}\label{eq:Galpha}
  G_{ii}^{(\alpha)}
  \coloneqq \left[\, \col_{\alpha_{ijk}}(G_{ii})\,\right]_{1\le j\le p,\,1\le k\le n}
\end{equation}
as the submatrix of the diagonal block $G_{ii}$ comprising the columns indexed by the linear coefficients $\alpha_i$, totaling $np$ columns. The following result reveals the low-rank structure of the off-diagonal Gram blocks.

\begin{theorem}[The off-diagonal Gram blocks] \label{thm:lowrank}
Let $\Phi$ be a rank-$p$ CTM in \eqref{eq:CTM} with all trainable parameters $\{\theta_i = (\vectorize(\alpha_i), \vectorize(\beta_i))\}_{i=1}^{d}$, and let $G=(G_{ij})_{1\le i,j\le d}$ be the CTM-induced Gram matrix \eqref{eq:gram}, blocked according to the spatial dimension $i$. Then for every off-diagonal block $G_{ij}$, $i\not = j$:
\begin{enumerate}
  \item[(a)] (\emph{column space inclusion})
        the columns of every off-diagonal block are controlled by the
        $\alpha$-columns of the corresponding diagonal block:
        \begin{equation}\label{eq:inclusion}
          \Range(G_{ij})\subseteq
          \Range\big(G_{ii}^{(\alpha)}\big)
          \subseteq \Range(G_{ii});
        \end{equation}
  \item[(b)] (\emph{rank bound}) every off-diagonal block is low-rank,
        \begin{equation}\label{eq:rankbound}
          \rank(G_{ij})\le np,
        \end{equation}
        independently of the spatial dimension $d$ and of the number of nonlinear parameters $\dim (\vectorize(\beta))$ in the hypothesis class \eqref{eq:hyp}.
\end{enumerate}
Since $G$ is symmetric, i.e.\ $G_{ij}^{\top}=G_{ji}$, the same statements hold for the transposed blocks with the roles of $i$ and $j$ exchanged:
\begin{equation*}
  \Range(G_{ij}^{\top})\subseteq \Range\big(G_{jj}^{(\alpha)}\big)
  \subseteq \Range(G_{jj}),
  \quad
  \rank(G_{ij}^{\top})\le np.
\end{equation*}
\end{theorem}

\begin{proof}

Fix $i\neq j$. We show that every column of $G_{ij}$ lies in $\Range(G_{ii}^{(\alpha)})$ in \eqref{eq:Galpha}; the rank bound then follows by dimension counting. Throughout the proof, we use the shorthand
\begin{equation*}
    v^{i}_{k} := h_{k}(x_i;\beta_{i}),\quad k=1,\dots,n,
\end{equation*} 
for the hypothesis functions \eqref{eq:hyp} evaluated at parameter values $\beta_i$ with input $x_i$, so that, in the CTM \eqref{eq:CTM},
$\varphi_{ij}(x_{i})=\sum_{k=1}^{n}\alpha_{ijk}v_{k}^{i}(x_{i}), \; j = 1,2,\dots, p$. Write $m_i = \dim (\vectorize(\beta_i))$, so that $\dim (\theta_i) = m_i + np$.

\noindent\textbf{Step 1: expansion of the Gram columns in the basis $\{A_{j_{1}k}\}$.}
Introduce the matrix $Q\in \mathbb{R}^{p\times p}$ and the vectors $A_{j_{1}k}\in\mathbb{R}^{m_{i}+np}$,
\begin{equation}\label{eq:QA}
  Q_{j_{1}j_{2}}
  \coloneqq \prod_{i_{1}\neq i}\int_{\Omega_{i_{1}}}
\varphi_{i_{1}j_{1}}\varphi_{i_{1}j_{2}}\,\td x_{i_{1}},
  \quad  A_{j_{1}k}
\coloneqq \int_{\Omega_{i}}
      \nabla_{\theta_i} \varphi_{ij_{1}}
      v_{k}^{i}\; \td x_{i},
\end{equation}
Substituting the CTM definition \eqref{eq:CTM} into \eqref{eq:gram} and factorizing the resulting integral over $\Omega$ into one-dimensional integrals shows that every column of the Gram blocks expands in the basis $\{A_{j_{1}k}\}$: using $\nabla_{\theta_{i}}\Phi=\sum_{j_{1}=1}^{p}\big(\prod_{i_{1}\neq i}\varphi_{i_{1}j_{1}}\big)\nabla_{\theta_i}\varphi_{ij_{1}}$ and $\partial \Phi/\partial\alpha_{ijk}=v_{k}^{i}\prod_{i_{1}\neq i}\varphi_{i_{1}j}$, the column of the diagonal block $G_{ii}$ indexed by $\alpha_{ij_{2}k_{1}}$ is
\begin{equation}\label{eq:colGii2}
  \col_{\alpha_{ij_{2}k_{1}}}(G_{ii})
  =\sum_{j_{1}=1}^{p} Q_{j_{1}j_{2}}\,A_{j_{1}k_{1}} .
\end{equation}

Similarly, let $\eta$ be any component of $\theta_j$ ($\eta$ may be a linear coefficient $\alpha_{jj_{2}k}$ or a component of the nonlinear parameter $\beta_{j}$; the argument is uniform in both cases). Using $\partial\Phi/\partial\eta=\sum_{j_{2}=1}^{p}\big(\prod_{i_{1}\neq j}\varphi_{i_{1}j_{2}}\big)\,\partial\varphi_{jj_{2}}/\partial\eta$ and substituting the basis expansion $\varphi_{ij_{2}}=\sum_{k_{1}=1}^{n}\alpha_{ij_{2}k_{1}}v_{k_{1}}^{i}$ into the resulting $\Omega_{i}$-integral, the column of $G_{ij}$ indexed by $\eta$ expands as \eqref{eq:colGij2} with
\begin{equation}\label{eq:b}
b^{(j_{2})}_{j_{1}}
\coloneqq
  \Big(\prod_{i_{1}\neq i,j}\int_{\Omega_{i_{1}}}
\varphi_{i_{1}j_{1}}\varphi_{i_{1}j_{2}}\,\td x_{i_{1}}\Big)  \Big(\int_{\Omega_{j}}\varphi_{jj_{1}}\frac{\partial \varphi_{jj_{2}}}{\partial\eta}\,\td x_{j}\Big).
\end{equation}
i.e.,
\begin{equation}\label{eq:colGij2}
  \col_{\eta}(G_{ij})
  =\sum_{j_{1}=1}^{p}\sum_{k_{1}=1}^{n}
\Big(\sum_{j_{2}=1}^{p}\alpha_{ij_{2}k_{1}}b^{(j_{2})}_{j_{1}}\Big)
     A_{j_{1}k_{1}} .
\end{equation}

Note that $b^{(j_{2})}_{j_{1}}$ in \eqref{eq:b} depends on $\eta$, although this dependence plays no role in the subsequent argument.

\noindent\textbf{Step 2: reduction to a consistent linear system.}
By \eqref{eq:colGii2}, every linear combination $\sum_{j_{2},k_{1}}c_{j_{2}k_{1}}\col_{\alpha_{ij_{2}k_{1}}}(G_{ii})$ equals $\sum_{j_{1},k_{1}}\big(\sum_{j_{2}}Q_{j_{1}j_{2}}c_{j_{2}k_{1}}\big)A_{j_{1}k_{1}}$. Comparing with \eqref{eq:colGij2}, it therefore suffices to find a matrix $C=(c_{j_{2}k_{1}})\in\mathbb{R}^{p\times n}$ such that
\begin{equation}\label{eq:system}
  Q\,C = B,
  \quad B_{\cdot k_{1}} \coloneqq \sum_{j_{2}=1}^{p}\alpha_{ij_{2}k_{1}}\,b^{(j_{2})}, \quad k_{1}=1,\dots,n,
\end{equation}
where $B_{\cdot k_{1}}$ denotes the $k_{1}$th column of $B\in\mathbb{R}^{p\times n}$. Since $\Range(Q)$ is a subspace, \eqref{eq:system} is solvable as soon as $b^{(j_{2})}\in\Range(Q)$ for every $j_{2}=1,\dots,p$.

To verify the latter, write $\Omega_{\setminus i} := \Omega_{1}\times\cdots\times\Omega_{i-1}\times\Omega_{i+1}\times\cdots\times\Omega_{d}$, $\bm{x}_{\setminus i} := (x_1, \dots, x_{i-1}, x_{i+1}, \dots, x_{d})$, and define functions on $\Omega_{\setminus i}$ by $\tilde u_{k}(\bm{x}_{\setminus i})\coloneqq \prod_{i_{1}\neq i}\varphi_{i_{1}k}(x_{i_{1}})$ and $\tilde v_{j_{2}}(\bm{x}_{\setminus i})\coloneqq \frac{\partial \varphi_{jj_{2}}(x_{j})}{\partial\eta}\prod_{i_{1}\neq i,j}\varphi_{i_{1}j_{2}}(x_{i_{1}})$. Then $Q_{j_{1}j_{2}}$ in \eqref{eq:QA} and $b^{(j_{2})}_{j_{1}}$ in \eqref{eq:b} satisfy $Q_{j_{1}j_{2}} = \langle \tilde u_{j_{1}},\tilde u_{j_{2}}\rangle_{L^{2}(\Omega_{\setminus i})}$ and $b^{(j_{2})}_{j_{1}} = \langle \tilde u_{j_{1}},\tilde v_{j_{2}}\rangle_{L^{2}(\Omega_{\setminus i})}$; equivalently, with the finite-rank operator $V:\mathbb{R}^{p}\to L^{2}(\Omega_{\setminus i})$, $Ve_{k}=\tilde u_{k}$, we have $Q=V^{*}V$ and $b^{(j_{2})}=V^{*}\tilde v_{j_{2}}$. The standard identity $\Range(V^{*}V)=\Range(V^{*})$ (which follows from $\ker(V^{*}V)=\ker(V)$ for finite-rank $V$) then yields $b^{(j_{2})}\in\Range(Q)$ for every $j_{2}=1,\dots,p$. Hence \eqref{eq:system} is consistent, even when $Q$ is singular; for instance, one may take the pseudoinverse solution $C=Q^{\dagger}B$.

\noindent\textbf{Step 3: conclusion.}
With $C=(c_{j_{2}k_{1}})$ solving \eqref{eq:system}, the expansions \eqref{eq:colGii2}--\eqref{eq:colGij2} give
\begin{equation*}
  \col_{\eta}(G_{ij})
  =\sum_{j_{2}=1}^{p}\sum_{k_{1}=1}^{n}
     c_{j_{2}k_{1}}\,\col_{\alpha_{ij_{2}k_{1}}}(G_{ii})
  \ \in\ \Range\big(G_{ii}^{(\alpha)}\big)
  \subseteq\Range(G_{ii})
\end{equation*}
for every $\eta$ in $\theta_j$. Since $\eta$ is arbitrary, $\Range(G_{ij})\subseteq\Range\big(G_{ii}^{(\alpha)}\big)$, which leads to (a) in Theorem~\ref{thm:lowrank}; the factorization $G_{ij}=G_{ii}^{(\alpha)}W_{ij}$ is a column-by-column restatement. Consequently, $G_{ij}$ factors through the subspace $\Range\big(G_{ii}^{(\alpha)}\big)$ of dimension at most $np$, so $\rank(G_{ij})\le np$, which is (b) in Theorem~\ref{thm:lowrank}.
\end{proof}
 
Note that the bound depends only on the number $np$ of linear coefficients of one factor, and not on $d$ or on $\dim\beta_{i}$; when the hypothesis functions are overparameterized ($\dim\beta_{i}\gg np$, hence $m_{i}+np \gg np$), every off-diagonal block is genuinely low-rank relative to the block size. As a corollary, the range of the full Gram matrix satisfies
\begin{equation}\label{eq:range_de}
    \Range(G) \subseteq \bigoplus_{i=1}^{d}\Range(G_{ii}).
\end{equation}
Theorem~\ref{thm:lowrank} holds for general CTMs with $n_{i}\neq n_j$, where the rank bound in \eqref{eq:rankbound} becomes $\rank(G_{ij})\le \min\{n_{i}, n_{j}\}\cdot p$. The low-rank off-diagonal structure enables the construction of efficient preconditioners (see, e.g., \cite{chen2024matrix,klockiewicz2022second}).

\subsection{The Nystr\"om approximation as a preconditioner for the Gram matrix} \label{subsec:Nystrom}

Leveraging the low-rank structure of the Gram matrices discussed in Section~\ref{subsec:lowrank}, we now develop efficient numerical schemes for solving the linear systems in \eqref{eq:ODE} based on Nystr\"om PCG~\cite{FrangellaTroppUdell2023}. We start by constructing a preconditioner for the regularized linear system of the form $(G + \lambda I)\gamma = b$ from a randomized Nystr\"om rank-$\ell$ approximation $\hat{G}_{\mathrm{nys}}$ of $G$ given by
\begin{equation}\label{eq:nys_approx}
    \hat{G}_{\mathrm{nys}} = (G\Omega)(\Omega^{\top}G \Omega)^{\dagger}(G\Omega)^{\top},
\end{equation}
where $G\in \mathbb{R}^{N\times N}$ ($N$ denotes the total number of trainable parameters in the target CTM), $\Omega\in \mathbb{R}^{N\times \ell}$ is a random test matrix and $(\Omega^{\top}G \Omega)^{\dagger}$ denotes the Moore-Penrose pseudoinverse of the $\ell$-by-$\ell$ matrix $\Omega^{\top}G \Omega$, in case the matrix is not positive definite. In practice, a small shift is introduced to the sketch matrix $G\Omega$ to improve stability (see Algorithm~\ref{alg:randomized_nystrom} for the details). Given the eigendecomposition $\hat{G}_{\mathrm{nys}}=U\hat{\Lambda}U^{\top}$, $\hat{\Lambda}\in \mathbb{R}^{\ell \times \ell}$, the preconditioner $P$ and its inverse $P^{-1}$ take the form
\begin{align}
P & = \frac{1}{\hat{\lambda}_\ell+\lambda}U(\hat{\Lambda}+\lambda I)U^{\top} + (I-UU^{\top}), \label{eq:nystrom-precond}\\
P^{-1} & = (\hat{\lambda}_\ell+\lambda)U(\hat{\Lambda}+\lambda I)^{-1}U^{\top} + (I-UU^{\top}), \notag
\end{align}
where $\hat{\lambda}_{\ell}$ denotes the $\ell$th largest eigenvalue of $\hat{G}_{\mathrm{nys}}$, which may be zero. Intuitively, $P$ damps the large eigenvalues of $G+\lambda I$ while leaving the small eigenvalues essentially untouched, thereby reducing the condition number of the preconditioned system $P^{-1/2}(G+\lambda I) P^{-1/2}$ to a modest constant when the rank $\ell$ is chosen proportional to the effective dimension: $d_{\mathrm{eff}}(G, \lambda):=\operatorname{tr} \bigl(G(G+\lambda I)^{-1} \bigr)$. The analysis in \cite{FrangellaTroppUdell2023} shows that with sketch size $\ell \geq 2\lceil 1.5\,d_{\mathrm{eff}}(G, \lambda)\rceil+1$, we have
\begin{equation*}
\mathbb{E}\bigl[\kappa_2(P^{-1/2}(G + \lambda I) P^{-1/2})\bigr]<28,
\end{equation*}
yielding a matrix-size-independent bound on the expected condition number. The following result provides perturbation bounds on $d_{\mathrm{eff}}(G, \lambda)$ and characterizes how the low-rank off-diagonal Gram blocks benefit the Nystr\"om PCG.

\begin{proposition}[Perturbation bounds on $d_{\mathrm{eff}}(G,\lambda)$]\label{prop:deff}
Let $G$ be the Gram matrix from Theorem~\ref{thm:lowrank}, partitioned into diagonal and off-diagonal contributions as $G = D + E$, where $D = \operatorname{diag}(G_{11}, \dots, G_{dd})$ collects the diagonal blocks and $E = G - D$ contains the off-diagonal blocks. Then
\begin{equation*}
    \left| d_{\mathrm{eff}}(G,\lambda) - d_{\mathrm{eff}}(D,\lambda) \right| \leq d_{\mathrm{eff}}(|E|,\lambda) \leq dnp,
\end{equation*}
where $|E| := Q|\Lambda| Q^{\top}$ is defined via the eigendecomposition $E = Q\Lambda Q^{\top}$, and
\begin{equation}\label{eq:deff_D}
    d_{\mathrm{eff}}(D,\lambda) = \sum_{i=1}^{d} d_{\mathrm{eff}}(G_{ii},\lambda).
\end{equation}
\end{proposition}
The proof is reported in the supplementary material (\ref{app:deff}). The off-diagonal coupling changes the effective dimension by at most $dnp$ relative to the sum of the effective dimensions of the diagonal blocks. For fixed CTM rank and a fixed feature architecture per coordinate, the diagonal blocks have uniformly bounded size, so the proposition implies that the effective dimension grows at most linearly with the spatial dimension. We include the pseudocode for computing the Nystr\"om approximation in eigendecomposition form in Algorithm~\ref{alg:randomized_nystrom} for completeness.

\begin{algorithm}
\caption{Randomized Nystr\"om approximation \cite[Algorithm~2.1]{FrangellaTroppUdell2023}}
\label{alg:randomized_nystrom}
\begin{algorithmic}[1]
\REQUIRE Symmetric positive semidefinite matrix $G \in \mathbb{R}^{N\times N}$, target rank $\ell$.
\ENSURE The eigendecomposition of the Nystr\"om approximation $\hat{G}_{\mathrm{nys}} = U \hat{\Lambda} U^{\top}$.
\STATE $\Omega = \mathrm{randn}(N, \ell)$ \COMMENT{Generate an $N \times \ell$ standard Gaussian random matrix.}
\STATE $[\Omega,\sim] = \mathrm{qr}(\Omega, 0)$ \COMMENT{Perform thin QR decomposition on $\Omega$.}
\STATE $Y = G\Omega$ \COMMENT{Compute the matrix sketch.}
\STATE $\nu = \mathrm{eps}(\|Y\|_{\mathrm{F}})$ \COMMENT{Compute the shift strength; $\mathrm{eps}(\cdot)$ denotes machine precision.}
\STATE $Y_{\nu} = Y + \nu\Omega$ \COMMENT{Apply the shift to $Y$ to improve the stability.}
\STATE $ C = \mathrm{chol}(\Omega^{\top} Y_{\nu})$ \COMMENT{Cholesky factorization of the $\ell\times\ell$ matrix $\Omega^{\top} Y_{\nu}$.}
\STATE $B = Y_{\nu}/C$ \COMMENT{$BB^{\top} = Y_{\nu}(\Omega^{\top}Y_{\nu})^{-1}Y_{\nu}^{\top}$ is the Nystr\"om approximation to $G+\nu I$}
\STATE $[U, \Sigma, \sim] = \mathrm{svd}(B, 0)$ \COMMENT{Thin SVD of $B$.}
\STATE $\hat{\Lambda} = \max\{0, \Sigma^2 - \nu I\}$ \COMMENT{Remove the shift effect in the eigenvalues.}
\end{algorithmic}
\end{algorithm}

The preconditioner in \eqref{eq:nystrom-precond} requires the eigendecomposition of the Nystr\"om approximation, computed via thin SVD in Algorithm~\ref{alg:randomized_nystrom}. Since SVD is known to achieve poor GPU utilization compared with Cholesky and QR~\cite{GatesTomovDongarra2018}, we instead adopt an SVD-free numerical scheme. Our modification is primarily inspired by \cite[Algorithm~2]{guzman-cordero2025improving}, where the Nystr\"om approximation is expressed via Cholesky factorization. 
In Nystr\"om sketch-and-solve, $(\hat{G}_{\mathrm{nys}}+\lambda I)^{-1}b$ is returned as the approximate solution, so a fixed sketch rank may limit the attainable accuracy. We instead use the sketch to precondition PCG, which iterates on the original system $(G+\lambda I)\gamma=b$ until the prescribed tolerance is reached.

We begin by rewriting the Nystr\"om preconditioner in \eqref{eq:nystrom-precond} as
\begin{equation}\label{eq:nys_rewrite}
P = \frac{1}{\hat{\lambda}_{\ell} + \lambda} \hat{G}_{\mathrm{nys}} + \left( I - \frac{\hat{\lambda}_{\ell}}{\hat{\lambda}_{\ell} + \lambda}UU^{\top} \right).
\end{equation}
Next, we introduce the matrix $B\in\mathbb{R}^{N\times \ell}$, an intermediate variable in Algorithm~\ref{alg:randomized_nystrom}, 
\begin{equation*}
    B = G\Omega C^{-1}, \quad C^{\top}C = \Omega^{\top}G\Omega, \quad BB^{\top} = \hat{G}_{\mathrm{nys}},
\end{equation*}
where we have assumed $G\Omega$ has full rank and ignored the small shift $\nu\Omega$ in Algorithm~\ref{alg:randomized_nystrom}. Furthermore, since $UU^{\top}$ in \eqref{eq:nys_rewrite} represents the orthogonal projection onto $\mathcal{R}(\hat{G}_{\mathrm{nys}})$ and $\mathcal{R}(\hat{G}_{\mathrm{nys}}) = \mathcal{R}(G\Omega)$, we may replace the costly eigenvector matrix $U$ in \eqref{eq:nys_rewrite} by the QR factor $[V,\sim]:= \mathrm{qr}(G\Omega, 0)$. Finally, replacing $\hat{\lambda}_{\ell}$ with a non-negative parameter $\delta$ yields a family of preconditioners
\begin{equation}\label{eq:nys_class}
    P(\delta) :=  I + \frac{1}{\delta + \lambda} BB^{\top}  - \frac{\delta}{\delta + \lambda}VV^{\top}, \quad \delta\in [0, +\infty),
\end{equation}
with $P(\hat{\lambda}_{\ell}) = P$ in \eqref{eq:nys_rewrite} that recovers the Nystr\"om preconditioner. To compute the inverse matrix $P(\delta)^{-1}$, observe that
\begin{equation*}
    P(\delta) = I + \frac{1}{\delta + \lambda} V\Big(MM^{\top} - \delta I \Big)V^{\top}, \quad M = V^{\top}B\in \mathbb{R}^{\ell\times \ell}.
\end{equation*}
By the Sherman--Morrison--Woodbury formula, we have
\begin{equation*}
   P(\delta)^{-1} = I - V(I+D(\delta))^{-1}D(\delta)V^{\top}, \quad D(\delta) = \frac{1}{\delta+\lambda}\Big(MM^{\top} - \delta I\Big),
\end{equation*}
where $I+D(\delta) = (\delta+\lambda)^{-1}(MM^{\top} + \lambda I)$ is positive definite, ensuring that $P(\delta)^{-1}$ is well-defined for all $\delta\geq 0$. Completing the computation yields
\begin{equation}\label{eq:P_inv}
    P(\delta)^{-1} = I - VV^{\top} + (\delta + \lambda)V\Big(MM^{\top} + \lambda I \Big)^{-1}V^{\top},
\end{equation}
where the matrix inverse $(MM^{\top} + \lambda I)^{-1}$ is computed via Cholesky decomposition. Overall, the thin SVD in Algorithm~\ref{alg:randomized_nystrom} is replaced by a thin QR and a Cholesky decomposition, and the SVD-free version is summarized in Algorithm~\ref{alg:cholesky_projection_nystrom}.

\begin{algorithm}
\caption{SVD-free Nystr\"om preconditioner}
\label{alg:cholesky_projection_nystrom}
\begin{algorithmic}[1]
\REQUIRE Symmetric positive semidefinite matrix $G \in \mathbb{R}^{N\times N}$, rank $\ell$, and regularization parameter $\lambda$.
\ENSURE Inverse of preconditioner $P^{-1}$ enabling $O(N\ell+\ell^{2})$ matrix--vector products.
\STATE $\Omega = \mathrm{randn}(N,\ell)$ \COMMENT{Generate a standard Gaussian random matrix.}
\STATE $[\Omega,\sim] = \mathrm{qr}(\Omega, 0)$ \COMMENT{Perform thin QR decomposition on $\Omega$.}
\STATE $Y = G\Omega$ \COMMENT{Compute the matrix sketch.}
\STATE $\nu = \mathrm{eps}(\|Y\|_{\mathrm{F}})$ \COMMENT{Compute the numerical shift; $\mathrm{eps}(\cdot)$ denotes machine precision.}
\STATE $Y_{\nu} = Y + \nu\Omega$ \COMMENT{Shift the sketch for numerical stability.}
\STATE $[V,R] = \mathrm{qr}(Y_{\nu},0)$ \COMMENT{$V$ is an orthonormal basis for $\mathcal{R}(Y_{\nu})$.}
\STATE $C = \mathrm{chol}(\Omega^{\top}Y_{\nu})$ \COMMENT{Cholesky factor of the $\ell\times\ell$ sketched matrix.}
\STATE Solve $MC = R$ for $M$ \COMMENT{$O(\ell^{3})$ triangular solves.}
\STATE $L = \mathrm{chol}(MM^{\top}+\lambda I)$ \COMMENT{Cholesky factor of the regularized projected matrix.}
\STATE $\delta = \max\{\lambda_{\min}(MM^{\top})-\nu,0\}$ \COMMENT{Remove the shift from the smallest eigenvalue and truncate at zero.}
\STATE \textbf{Return} $P^{-1}$ in \eqref{eq:P_inv} with $(MM^{\top} + \lambda I)^{-1} = L^{-1}L^{-\top}$.
\end{algorithmic}
\end{algorithm}
In Algorithm~\ref{alg:cholesky_projection_nystrom}, we have the identity
\begin{equation*}
   MM^{\top}  = R(\Omega^{\top}Y_{\nu})^{-1}R^{\top} = V^{\top} \big(Y_{\nu}(\Omega^{\top}Y_{\nu})^{-1}Y_{\nu}^{\top}\big)V.
\end{equation*}
Since $Y_{\nu} = (G+\nu I)\Omega$ and $Y_{\nu}(\Omega^{\top}Y_{\nu})^{-1}Y^{\top}_{\nu}$ is the Nystr\"om approximation to $G+\nu I$, applying the eigenvalue correction in Algorithm~\ref{alg:randomized_nystrom} gives 
$\delta=\max\{\lambda_{\min}(MM^{\top})-\nu,0\}$ as an estimate of $\hat{\lambda}_{\ell}$. The smallest eigenvalue of $MM^{\top}$ can be estimated via shifted inverse iteration or block Lanczos iteration~\cite[Ch.~6]{Saad2011}.

The randomized Nystr\"om preconditioners discussed so far both sample the column space of $G$ with a dense
Gaussian test matrix. 
A more economical choice is to sample one parameter block at a time.
If $\omega$ is supported on block $j$, then $(G\omega)_i=G_{ij}\omega_j$.
For fixed $i$, Theorem~\ref{thm:lowrank} shows that all such contributions with $j\ne i$ lie in the same subspace $\Range(G_{ii}^{(\alpha)})$ of dimension at most $np$. This observation motivates a sketching operator that respects the block structure of the parameterization.
Concretely, we replace the dense test matrix in
Algorithm~\ref{alg:cholesky_projection_nystrom} by a block-diagonal Gaussian matrix $\Omega = \operatorname{diag}(\Omega_1,\dots,\Omega_d)$, where $N_i$ is the number of parameters in block $i$ and
$\Omega_i\in\mathbb{R}^{N_i\times\ell_i}$ samples the range of $G_{ii}$ independently. The block-diagonal structure of $\Omega$ allows $G\Omega$ to be assembled from independent column-block products $G_{:,j}\Omega_j$, while each $\Omega_i$ can be orthonormalized locally. The resulting $Y_{\nu}=(G+\nu I)\Omega$ and $\Omega^{\top}Y_{\nu}$ generally contain cross-block couplings, so the QR factorization of $Y_{\nu}$ and the Cholesky factorizations in Algorithm~\ref{alg:cholesky_projection_nystrom} remain global.
We refer to this variant as \emph{Block-Raw Nystr\"om}.

Following the randomized range-finder paradigm of \cite[Section~4]{halko2011finding}, we refine the local sketches by biasing each $\Omega_i$ towards the dominant spectral directions of $G_{ii}$ through the power filter $G_{ii}\Omega_i$ prior to orthonormalization. 
We denote this variant by \emph{Block-Range Nystr\"om}. It applies Block-Raw to the filtered sketch, emphasizing the leading eigendirections of each diagonal block with the aim of improving the approximation of the dominant spectrum of $G$ at the same total sketch rank $\ell$.
We emphasize that, in contrast to the classical Nystr\"om PCG and its SVD-free variant, for which condition number guarantees in terms of the effective dimension are available \cite{FrangellaTroppUdell2023}, the block-structured constructions presented here are heuristic in nature: the block-diagonal prior on $\Omega$ breaks the random-matrix-theoretic analysis of dense Gaussian sketches, and a rigorous quantification of the preconditioning quality is left to future work. 
The resulting construction is summarized in Algorithm~\ref{alg:BR_nystrom_v2}. We evaluate both block variants in the PCG benchmarks reported in Section~\ref{subsec:PCG_BM}.

\begin{algorithm}
\caption{Block-Raw/Range Nystr\"om preconditioner for Gram matrix $G$ \eqref{eq:gram}}
\label{alg:BR_nystrom_v2}
\begin{algorithmic}[1]
\REQUIRE Block-structured $G=(G_{ij})_{1\le i,j\le d}\in\mathbb{R}^{N\times N}$ with $G_{ii}\in\mathbb{R}^{N_i\times N_i}$; local ranks $\ell_i>0$, total $\ell = \sum_{i=1}^{d}\ell_i$; regularization $\lambda>0$; mode $\in\{\textsc{Raw},\textsc{Range}\}$.
\ENSURE Factors defining $P^{-1}$ with $O(N\ell + \ell^{2})$ matrix--vector product cost.
\STATE $\Omega = \diag(\Omega_1, \Omega_{2}, \dots, \Omega_{d}), \; \Omega_i = \mathrm{randn}(N_i,\ell_i)$. \COMMENT{Block-diagonal Gaussian sketch.}
\FOR{$i=1,\dots,d$ \textbf{in parallel}}
\STATE Set $\widetilde{\Omega}_i = 
\begin{cases}
\Omega_i, & \text{if mode}=\textsc{Raw},\\
G_{ii}\Omega_i, & \text{if mode}=\textsc{Range}.
\end{cases}$
\STATE $[\Omega_i,\sim] = \mathrm{qr}(\widetilde{\Omega}_i, 0)$. \COMMENT{Local orthonormal basis.}
\ENDFOR
\STATE \textbf{Execute Lines 3--10 of Algorithm~\ref{alg:cholesky_projection_nystrom}} 
       with the block-diagonal $\Omega$.
\STATE \textbf{Return} $P^{-1}$ as in \eqref{eq:P_inv}.
\end{algorithmic}
\end{algorithm}

\begin{table}[htbp]
\centering
\caption{Setup costs of the four Nystr\"om preconditioners for equal block sizes $N_i=N/d$ and local sketch ranks $\ell_i=\ell/d$, where $\ell$ is the total sketch rank. All entries are given in $O(\cdot)$ notation, with blockwise costs summed over all $d$ blocks.}
\label{tab:pcg-cost}
\begin{tabular}{@{}lccc@{}}
\toprule
Method & Sketch product $G\Omega$ & Preparation of $\Omega$ & \shortstack{Factorization} \\
\midrule
Nystr\"om PCG & $N^2\ell$   & $N\ell^2$  & $N\ell^2$ \\
SVD-free      & $N^2\ell$   & $N\ell^2$  & $N\ell^2+\ell^3$ \\
Block-Raw     & $N^2\ell/d$ & $N\ell^2/d^2$ & $N\ell^2+\ell^3$ \\
Block-Range   & $N^2\ell/d$ & $N\ell^2/d^2+\underbrace{N^2\ell/d^2}_{%
  \mathclap{\text{power filter }G_{ii}\Omega_i}}$ & $N\ell^2+\ell^3$ \\
\bottomrule
\end{tabular}
\end{table}

Table~\ref{tab:pcg-cost} compares the setup costs of the four preconditioners at the same total sketch rank $\ell$.
For both block variants, the block-diagonal structure of $\Omega$ allows $G\Omega$ to be formed from the column-block products $G_{:,j}\Omega_j$, reducing the total cost of this step from $O(N^2\ell)$ to $O(N^2\ell/d)$.
In preparing $\Omega$, the local QR factorizations cost $O(N\ell^2/d^2)$ in total, compared with $O(N\ell^2)$ for the global QR factorization.
Block-Range additionally applies the power filter $G_{ii}\Omega_i$ before each local QR factorization, at a total cost of $O(N^2\ell/d^2)$ compared with $O(N^2\ell/d)$ for forming $G\Omega$ with the block-diagonal sketch.
Both the local bases and the column-block products can be computed in parallel across blocks.
After sketching, both block variants use the same global factorizations as the SVD-free method and have the same per-iteration cost.

\section{The Initialization of Dynamical Parametric Methods} \label{sec:ini}

In this section, we address the second limitation identified in Section~\ref{sec:review}, namely the initial value selection, within the general dynamical parametric framework. We begin with a review of existing approaches, which will serve as baselines for the subsequent discussion.

\subsection{Baselines: Adam+L-BFGS and Gauss--Newton with line search} \label{subsec:baseline}

Given a general parametric function class $\{\Phi(\bm{x}; \theta)\}$, the initial value selection, as suggested by \eqref{eq:LS_ini}, corresponds to the following Tikhonov-regularized nonlinear least-squares problem:
\begin{equation}\label{eq:lsqnon}
\min_{\theta}  \mathcal{J}_{1}(\theta; \lambda) = \frac{1}{2}\left\| \Phi(\cdot; \theta) - u_{0} \right\|^{2}_{L^{2}(\Omega)} + \frac{\lambda}{2} \|\theta\|^2.
\end{equation}
Since $\Phi(\cdot; \theta)$ is typically over-parameterized, Eq.~\eqref{eq:lsqnon} resembles the supervised learning problems arising in PINNs with weight decay when $\lambda>0$, where the Adam+L-BFGS hybrid optimization paradigm has become standard practice~\cite{rathore2024challenges}. Specifically, Adam is employed in the early stage for its robustness to poorly conditioned gradients and highly non-convex loss landscapes, while L-BFGS is subsequently invoked to exploit the local curvature information and achieve higher precision near the optimum.

A more recent alternative is the Gauss--Newton natural gradient descent with line search~\cite{jnini2025gauss}, hereafter referred to as Gauss--Newton. Let $\theta_{k}$ denote the current parameter value. Linearizing $\Phi(\bm{x}; \theta_{k}+\Delta \theta)$ about $\theta_k$ yields the least-squares problem
\begin{equation*}
    \min_{\Delta \theta} \frac{1}{2}\left\| \nabla^{\top}_{\theta} \Phi(\cdot; \theta_{k})\Delta \theta  - (u_{0} - \Phi(\cdot; \theta_k))   \right\|^{2}_{L^{2}(\Omega)}  + \frac{\lambda}{2} \| \theta_{k} + \Delta \theta\|^{2},
\end{equation*}
whose normal equation gives the update direction $\delta \theta_{k} := -\left( G(\theta_{k}) + \lambda I \right)^{-1}g_{k}$ with
\begin{equation}\label{eq:norma_eq}
g_{k}:=\nabla_{\theta}\mathcal{J}_{1}(\theta_{k};\lambda)
=-\int_{\Omega}\bigl(u_{0}(\bm{x})-\Phi(\bm{x};\theta_{k})\bigr)\nabla_{\theta}\Phi(\bm{x};\theta_{k})\,\td\bm{x}+\lambda\theta_{k},
\end{equation}
where $G(\theta_k)$ denotes the Gram matrix, which is identical to the Gram matrix in the Dirac--Frenkel ODE system \eqref{eq:ODE}. Here, the emergence of the Gram matrix is not coincidental, but rather reflects the naturally induced metric of the $L^{2}$ function space when restricted to the tangent space of the parametric manifold~\cite{pmlr-v235-muller24d}. The Gauss--Newton update is then
$\theta_{k+1} = \theta_{k} + \eta_{k} \delta \theta_{k}$ with $\eta_{k}$ determined by line search. The update direction $\delta\theta_k$ defined above differs from the standard Levenberg--Marquardt update. Specifically, our regularized problem penalizes the norm of the parameters $\|\theta_k + \Delta\theta\|$ rather than the norm of the update $\|\Delta\theta\|$, which modifies the gradient $g_k$ in \eqref{eq:norma_eq}. 

For completeness, we include the pseudocode for the two baselines in the supplementary materials (\ref{app:adam_GN}). 
In the Burgers experiment (Section~\ref{subsec:Burgers}), even Gauss--Newton initializations with comparable fitting errors yield substantially different errors after time evolution.
In an over-parameterized model, different parameterizations that fit the same initial condition can give rise to different tangent spaces and hence different projected dynamics.
We therefore supplement the fitting objective in \eqref{eq:lsqnon} with a measure of how well the initial tangent space represents the PDE vector field.

\subsection{The projection defect as a regularizer} \label{subsec:proj_error}

Given the evolutionary PDE \eqref{eq:PDEs} and the parameterization $\hat{u}(\bm{x}, t) = \Phi(\bm{x};\theta(t))$, we define the projection defect of an initial parameter $\theta$ as
\begin{equation}\label{eq:proj_error}
  \mathcal{J}_{2}(\theta) := \min_{\gamma}  \mathcal{L}(\theta, \gamma)
  = \mathcal{L}(\theta, \gamma_{\mathrm{opt}}),
\end{equation}
where $\mathcal{L}(\theta,\gamma)$ is the Dirac--Frenkel loss in \eqref{eq:DF} and $\gamma_{\mathrm{opt}}$ satisfies the corresponding normal equation \eqref{eq:normal}. Since solving \eqref{eq:normal} exactly is numerically delicate when the Gram matrix $G(\theta)$ is ill-conditioned, we introduce the regularized solution
\begin{equation}\label{eq:gamma_hat}
    \hat{\gamma}_{\mathrm{opt}} := \big(G(\theta) + \mu I \big)^{-1} \int_{\Omega} \mathcal{N}\big(\Phi(\bm{x};\theta)\big)\,\nabla_{\theta}\Phi(\bm{x}; \theta) \td \bm{x},
\end{equation}
and define the computable residual $
    \hat{\mathcal{J}}_{2}(\theta):= \mathcal{L}(\theta, \hat{\gamma}_{\mathrm{opt}})\geq \mathcal{J}_2(\theta)$.
This suggests the following criterion for balancing initial-data fitting and dynamical accuracy:
\begin{equation}\label{eq:augmented}
    \min_{\theta} \; \mathcal{J}_{1}(\theta; \lambda) + c\,\hat{\mathcal{J}}_2(\theta), \quad \lambda >0,
\end{equation}
where $c>0$ is a weighting factor. To construct the defect direction, we differentiate $\mathcal{L}(\theta,\hat{\gamma}_{\mathrm{opt}})$ with $\hat{\gamma}_{\mathrm{opt}}$ held fixed. For an exact inner solve, this gives the gradient of the regularized inner minimum $\min_\gamma\{\mathcal{L}(\theta,\gamma)+\frac{\mu}{2}\|\gamma\|^2\}$, while the step length is selected using the initial-data fitting loss.

To clarify the connection between the regularized residual $\hat{\mathcal{J}}_{2}$ and the short-time approximation error $\|u(\cdot, h) - \hat{u}(\cdot,h)\|_{L^{2}}$ for infinitesimal $h>0$, we introduce the formal first-order expansion of the PDE solution
\begin{equation*}
    u(\cdot, h) = u_{0} + h\,\mathcal{N}(u_{0}) + o(h),
\end{equation*}
and the dynamical parametric approximation generated by one forward Euler step,
\begin{equation*}
    \hat{u}(\cdot, h)
    = \Phi(\cdot;\hat{\theta}_{0} + h \hat{\gamma}_{\mathrm{opt}})
    = \Phi(\cdot;\hat{\theta}_{0})
    + h\,\nabla_{\theta}\Phi(\cdot;\hat{\theta}_{0})\cdot\hat{\gamma}_{\mathrm{opt}}
    + o(h),
\end{equation*}
where $\hat{\theta}_0$ denotes the initialization and $\hat{\gamma}_{\mathrm{opt}}$ is defined by \eqref{eq:gamma_hat} with $\theta = \hat{\theta}_0$. Writing $\hat{u}_0 = \Phi(\cdot;\hat{\theta}_{0})$, subtracting the two expansions and applying the triangle inequality yields the error decomposition
\begin{equation*}
\begin{split}
\|u(\cdot, h) - \hat{u}(\cdot,h)\|_{L^{2}}
\leq & \| u_0 - \hat{u}_0 \|_{L^{2}}
+ h\Bigl(
\| \mathcal{N}(u_0) - \mathcal{N}(\hat{u}_0)\|_{L^2} \\
& + \| \mathcal{N}(\hat{u}_0)
-\nabla_{\theta}\Phi(\cdot;\hat{\theta}_0)\cdot\hat{\gamma}_{\mathrm{opt}}\|_{L^2}
\Bigr)
+o(h).
\end{split}
\end{equation*}
Here, $\| u_0 - \hat{u}_0 \|_{L^{2}}$ is the static initialization error, $\| \mathcal{N}(u_0) - \mathcal{N}(\hat{u}_0)\|_{L^2}$ measures the mismatch between the exact and parametric vector fields induced by the initial approximation, and
\begin{equation*}
\| \mathcal{N}(\hat{u}_0)-\nabla_{\theta}\Phi(\cdot;\hat{\theta}_0)\cdot\hat{\gamma}_{\mathrm{opt}}\|_{L^2}
= \sqrt{2\hat{\mathcal{J}}_{2}(\hat{\theta}_0)}
\end{equation*}
is the instantaneous residual of the regularized tangent velocity.

This decomposition clarifies the role of initialization. The data-fidelity term in $\mathcal{J}_1$ controls the initial displacement $\|u_0-\hat{u}_0\|_{L^2}$, while $\sqrt{2\hat{\mathcal{J}}_2}$ measures the mismatch between $\mathcal{N}(\hat{u}_0)$ and the regularized tangent velocity, which enters the bound at order $h$. The remaining vector-field mismatch can be controlled indirectly through sufficiently accurate fitting of $u_0$ in $H^s$; more precisely, if $\mathcal{N}$ is locally Lipschitz from $H^{s}(\Omega)$ into $L^{2}(\Omega)$, then
\begin{equation*}
\| \mathcal{N}(u_0) - \mathcal{N}(\hat{u}_0)\|_{L^2}
\leq C_{\mathcal{N}}\|u_0-\hat{u}_0\|_{H^s}.
\end{equation*}
This observation also motivates Sobolev-weighted fidelity terms as an operator-adapted alternative to explicitly penalizing $\|\mathcal{N}(u_0)-\mathcal{N}(\hat{u}_0)\|_{L^2}$ or $\|u_0-\hat{u}_0\|_{H^s}$. Consequently, using $\hat{\mathcal{J}}_2$ to bias the initialization direction targets the residual contribution to the $O(h)$ error term; in the Burgers experiment this reduces the short-time error by four orders of magnitude at matched initial fitting accuracy (Section~\ref{subsec:Burgers}).

This short-time analysis motivates using the defect to favor initial parameters that better represent the initial PDE dynamics among those that fit the initial data equally well. The derivation and implementation details are given in Sections~\ref{app:framework} and~\ref{app:ini} of the supplementary material.

\section{A Dynamical Low-Rank Parametric Method for the Vlasov--Poisson Equation} \label{sec:VP}

In this section, we use the Vlasov--Poisson (VP) equation as a motivating example to address the third limitation identified in Section~\ref{sec:review}. Specifically, we extend dynamical parametric methods to evolutionary PDEs whose operator $\mathcal{N}$ in \eqref{eq:PDEs} involves integral operators, such as $\Delta^{-1}$.

\subsection{The existing dynamical low-rank methods for the Vlasov--Poisson equation} \label{sec:VP1}

We consider the VP system posed on the phase space,
\begin{equation}\label{eq:VP}
\begin{split}
& \frac{\partial }{\partial t}f(t,x,v) + v\cdot\nabla_x f(t,x,v) + E(t,x) \cdot \nabla_v f(t,x,v) = 0, \\
& E(t,x) = - \nabla_{x}\phi(t,x), \quad  -\Delta \phi(t,x) = \rho(t,x), \quad \rho(t,x) = \int_{\Omega_v} f(t,x,v) dv - 1,
\end{split}
\end{equation}
where $(x,v)\in \Omega = \Omega_x \times \Omega_v$ denote the position and velocity variables, respectively. The VP system describes the evolution of a collisionless plasma (or, with the opposite sign, a self-gravitating system), where the Vlasov equation governs the evolution of the distribution function $f$ under the self-consistent field $E$, and the Poisson equation recovers $E$ from the charge density $\rho$. The constant term in $\rho$ models a uniform neutralizing background.

Dynamical low-rank approximations (DLRA) have been successfully applied to the VP system, notably through the projector-splitting integrator \cite{einkemmer2018lowrank} and a subsequent variational formulation handling inflow boundary conditions \cite{uschmajew2024dynamical}; we refer to \cite{einkemmer2025review} for a comprehensive review. 
Recent developments include dynamical tensor-train methods for kinetic equations \cite{wang2026dynamical} and a low-rank scheme for the Vlasov--Poisson--Fokker--Planck system \cite{zhang2026separable}.
After discretizing the phase space by $H^{1}$-conforming finite elements, DLRA seeks a rank-$r$ approximation to the solution of \eqref{eq:VP} in the variable-separated form
\begin{equation}\label{eq:DLRA}
    f_{r}^{h}(t,x,v) = \sum_{\alpha=1}^{n_{x}}\sum_{\beta=1}^{n_{v}} f_{\alpha\beta}(t)\,
    \varphi_{\alpha}(x)\psi_{\beta}(v),
\end{equation}
where the coefficient matrix $(f_{\alpha\beta}(t)) \in \mathbb{R}^{n_{x} \times n_{v}}$ has rank at most $r$. The expansion in \eqref{eq:DLRA} is linear in the coefficients $f_{\alpha\beta}(t)$: the basis functions $\{\varphi_\alpha\}$ and $\{\psi_\beta\}$ are prescribed in advance and remain static throughout the evolution. This should be contrasted with the CTMs considered in Section~\ref{sec:review}, where the evolution of the parameters $\theta(t)$ affects the representation in a nonlinear fashion (formally, the former is recovered from the latter by freezing all nonlinear parameters $\beta$ in \eqref{eq:CTM}). We note that at the continuous level, DLRA is formulated on the nonlinear rank-$r$ manifold $\mathcal{M}_r$ \cite{einkemmer2018lowrank}; the linearly parametric structure emerges only after the phase-space discretization is fixed.

To apply dynamical parametric methods, we need to introduce the transport structure of the VP equation  \cite{ambrosio2017lagrangian}. Indeed, the VP system can be rewritten as
\begin{equation}\label{eq:VP_trans}
    \frac{\partial}{\partial t} f + b\cdot \nabla_{x,v}f = 0, \quad
    E = -\nabla_{x}(-\Delta)^{-1}\rho, \quad
    \rho(t,x) = \int_{\Omega_v} f(t,x,v) dv - 1,
\end{equation}
where the vector field $b(t,x,v) := (v, E(t,x))$ is divergence-free in the phase-space variables, i.e., $\nabla_{x,v}\cdot b = 0$, and is coupled to $f$ through the self-consistent force field $E$. The divergence-free property reflects the Liouville theorem for the underlying Hamiltonian particle dynamics and implies that the flow of $b$ preserves the phase-space volume, so that, in particular, all $L^p$ norms of $f$ are conserved along the evolution.

Comparing \eqref{eq:VP_trans} with the evolutionary PDE form \eqref{eq:PDEs}, we identify $u$ with $f$ and define $\mathcal{N}$ as
\begin{equation*}
    \mathcal{N}(f) = -(v, E)^{\top}\cdot \nabla_{x,v}f, \quad E(t,x) = -\nabla_{x}(-\Delta)^{-1}\Big(\int_{\Omega_v} f(t,x,v) \td v - 1 \Big),
\end{equation*}
which involves the integral operator $\Delta^{-1}$. Since $E$ depends on $f$ through the Poisson equation, evaluating $\mathcal{N}(f)$ requires computing the self-consistent field. We seek a low-rank, variable-separated approximation of $E$ so that the field term $E\cdot\nabla_v f$ retains a variable-separated representation. The corresponding integrals in the projected system then reduce to sums of products of one-dimensional integrals.

\subsection{The rank-controlled variable-separated solution of the Poisson equation} \label{subsec:low_rank_P}

To address the issue raised at the end of Section~\ref{sec:VP1}, we develop a numerical scheme for computing $\Delta^{-1}$ in \eqref{eq:VP_trans} that preserves the low-rank variable-separated structure of the source term $\rho$. 
The scheme yields a rank-controlled approximation of the potential, with its separation rank bounded in terms of the source rank and the number of exponential terms. This separated form allows the field term in the projected VP equations to be evaluated using one-dimensional quadrature, avoiding the exponential cost of full tensor-product quadrature.
We therefore refer to it as the \emph{rank-controlled} variable-separated solution of the Poisson equation.

Consider the $d$-dimensional Poisson equation on $\Omega = [-\pi, \pi]^{d}$ with variable-separated source term $g(\bm{x})\in H^{s}(\Omega)$ for some $s\geq 0$ and periodic boundary conditions
\begin{equation}\label{eq:Poi}
    -\Delta u = g, \quad  g(\bm{x}) = \sum_{j=1}^{p} \prod_{i=1}^{d} g_{ij}(x_i),
\end{equation}
and we assume the compatibility condition $\int_{\Omega} g \td \bm{x} = 0$. In our application, $g(\cdot)$ corresponds to $\rho(t,\cdot)$ in \eqref{eq:VP_trans} at a fixed time point, which is variable-separated given that $f$ is approximated by a CTM, denoted as $\hat{f}$.

We adopt the variable-separated solution to the Poisson equation proposed in \cite{BeylkinMohlenkamp2002} and establish its efficiency by proving that the solution rank remains free from the curse of dimensionality. The construction starts from the approximation of $r(x) = 1/x$ on the interval $[1,R]$ by sums of exponential functions,
\begin{equation}\label{eq:exp}
    r(x) \approx s_{k}(x):= \sum_{\ell=1}^{k} \alpha_{\ell} \exp(-\beta_{\ell}x), \quad x\in [1, R],
\end{equation}
where $\alpha_\ell, \beta_\ell$ are real positive coefficients to be determined. The error of the approximation in \eqref{eq:exp} decays exponentially in $k$ for fixed $R$ \cite{BraessHackbusch2005},
\begin{equation}\label{eq:error_rate}
        \min_{\alpha_\ell, \beta_{\ell}} \left\| r(x) - s_{k}(x)\right\|_{L^{\infty}([1,R])} \leq 16 \exp\left(-\frac{k\pi^2}{\ln(8R)}\right).
\end{equation}
Recall that the $d$-dimensional Laplace operator on $\Omega$, $-\Delta: H^{2}(\Omega)\rightarrow L^{2}(\Omega)$, admits eigenpairs $(\|\bm{k}\|_{2}^2, \exp(i\bm{k}\cdot\bm{x}))$. The inverse Laplacian acts diagonally on each Fourier mode by restricting to the finite Fourier space $T_{N}:=\spa \{\exp(i\bm{k}\cdot\bm{x}), \; 0< \|\bm{k}\|_{\infty} \leq N\}$,
\begin{equation*}
    (-\Delta)^{-1} \exp(i\bm{k}\cdot\bm{x}) = \|\bm{k}\|_{2}^{-2}\exp(i\bm{k}\cdot\bm{x}).
\end{equation*}
This spectral representation suggests approximating $(-\Delta)^{-1}$ by a sum of semigroups.

\begin{lemma}[Approximating $(-\Delta)^{-1}$ by sums of semigroups]\label{lem:2}
For any $\epsilon\in (0,1)$, there exists a rank-$k$ separated representation of the operator $(-\Delta)^{-1}:T_{N}\rightarrow T_{N}$ satisfying
\begin{equation*}
    \Big\| (-\Delta)^{-1} - \sum_{\ell=1}^{k} \alpha_{\ell} \exp(\beta_\ell \Delta) \Big\| \leq \epsilon,
\end{equation*}
where $\|\cdot\|$ denotes the operator norm on the space of bounded linear operators on $T_{N}$ and $k\ge \frac{\log(16/\epsilon)\log(8dN^2)}{\pi^2}$.
\end{lemma}

Lemma~\ref{lem:2} corresponds to \cite[Theorem 4]{BeylkinMohlenkamp2002}, which was stated without proof. We report the proof in the supplementary material (\ref{app:low_rank}) for completeness. Now we are ready to develop the variable-separated solution to the Poisson problem~\eqref{eq:Poi} and establish its error bound. Given a Poisson problem~\eqref{eq:Poi} and a separated representation of $\Delta^{-1}$ in Lemma~\ref{lem:2}, we propose the following separated solution of rank-$kp$
\begin{equation}\label{eq:sep_sol}
    \tilde{u}(\bm{x}) := \sum_{\ell=1}^{k} \alpha_{\ell} \exp(\beta_\ell \Delta) g(\bm{x}) = \sum_{\ell=1}^{k} \alpha_{\ell}\sum_{j=1}^{p} \prod_{i=1}^{d} \tilde{u}_{ij}(x_{i}, \beta_{\ell}),
\end{equation}
where $\tilde{u}_{ij}(x_i,\cdot)$ is the solution of the following one-dimensional heat equation
\begin{equation*}
    \frac{\partial}{\partial t} \tilde{u}_{ij}(x_i,t) = \frac{\partial^2}{\partial x_i^2}\tilde{u}_{ij}(x_i,t), \quad \tilde{u}_{ij}(x_i,0) = g_{ij}(x_i).
\end{equation*}
For a source of separation rank $p$, the approximate potential in \eqref{eq:sep_sol} has separation rank at most $kp$. Thus, this rank-controlled construction retains the low-rank, variable-separated structure of $\mathcal{N}(\hat{u})$.
With this separated representation, the phase-space integrals involving the electric field reduce to sums of products of one-dimensional integrals.
The self-consistent field can therefore be incorporated into the tensor-parametric evolution using the same one-dimensional quadrature approach as for the free transport term.
The following theorem gives an error bound for the resulting Poisson approximation.
\begin{theorem}[The rank-controlled solution of the Poisson equation]  \label{prop:1}
   Let $g\in H^s(\Omega)$, $s\geq 0$, be a nonzero source term in the Poisson problem~\eqref{eq:Poi}. For any $0<\epsilon<1$ and any positive integer $N$, the proposed rank-$kp$ variable-separated solution $\tilde{u}$ \eqref{eq:sep_sol} satisfies
   \begin{equation*}
     \|g\|_{L^{2}}^{-1}\|u - \tilde{u}\|_{L^2} \leq \epsilon + O(N^{-s}),
   \end{equation*}
   where $k$ follows Lemma~\ref{lem:2}.
\end{theorem}
The proposed solution is of rank-$kp$, where $p$ is the rank of the source term and $k = O(\ln (dN^2)\cdot \ln(\epsilon^{-1}))$. The dependence on $d$ is logarithmic at fixed $N$ and $\epsilon$, while the rank also depends on the source rank $p$. The proof of Theorem~\ref{prop:1} and numerical details, e.g., practical ways of identifying the coefficients in \eqref{eq:exp} are included in the supplementary material (\ref{app:low_rank}).

\begin{remark} \label{rk:elliptic}
The same semigroup idea extends, under an appropriate spectral gap and self-adjoint boundary conditions, to a class of divergence-form uniformly elliptic operators of the form
\begin{equation}\label{eq:elliptic}
    \mathcal{A} u(\bm{x}) = -\sum_{i=1}^{d} \frac{\partial}{\partial x_i}\left( a_i(x_i) \frac{\partial u}{\partial x_i} \right), \quad \bm{x}\in \mathbb{R}^{d},
\end{equation}
where the coefficients $\{a_{i}(x_i)\}$ each depend only on a single variable and satisfy the uniform ellipticity condition. The Fourier basis in the previous analysis is then replaced by the product eigenfunctions of one-dimensional Sturm--Liouville operators, whose completeness follows from the spectral theory of compact self-adjoint operators. This generalization allows us to extend the method to cases where $\mathcal{N}$ in \eqref{eq:PDEs} involves the integral operator $\mathcal{A}^{-1}$ for elliptic $\mathcal{A}$ of the form \eqref{eq:elliptic}. We defer the details to the supplementary material (\ref{app:elliptic}). We do not use this extension in the experiments in Section~\ref{sec:Num_Exp}.
\end{remark}

\section{Numerical Experiments} \label{sec:Num_Exp}

\subsection{Nystr\"om PCG benchmark}
\label{subsec:PCG_BM}
\begin{figure}[htbp]
  \centering
  \includegraphics[width=.9\linewidth]{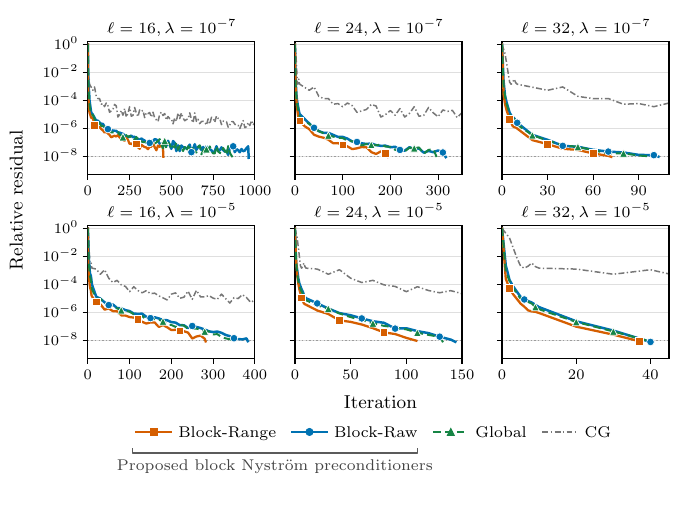}
  \caption{Relative residuals versus iteration for the 10D transport Gram system. At each indicated $\lambda$, the block methods use $\ell$ sketch vectors per block and Global uses $10\ell$ in total. The dotted horizontal line marks the stopping tolerance of $10^{-8}$.}
  \label{fig:PCG_hyp}
\end{figure}

\begin{figure}[htbp]
  \centering
  \includegraphics[width=.9\linewidth]{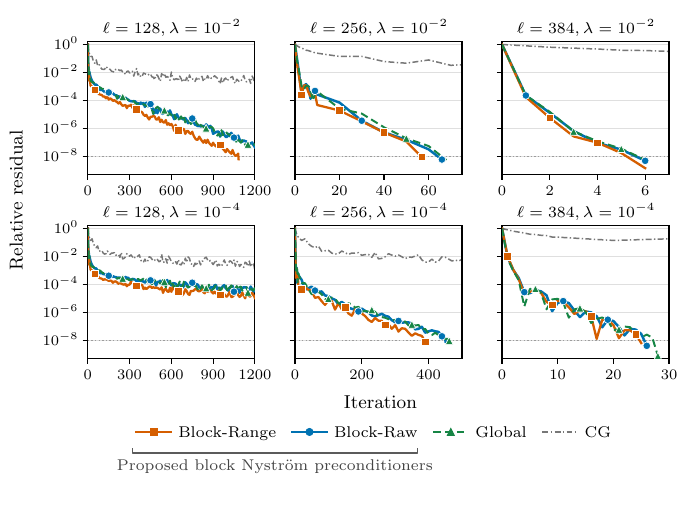}
  \caption{Relative residuals versus iteration for the 2D Navier--Stokes Gram system. At each indicated $\lambda$, the block methods use $\ell$ sketch vectors per block and Global uses $2\ell$ in total. The dotted horizontal line marks the stopping tolerance of $10^{-8}$, and the iteration limit is 1,200.}
  \label{fig:PCG_ns}
\end{figure}

In Section~\ref{subsec:Nystrom} we introduce the SVD-free Nystr\"om PCG (Algorithm~\ref{alg:cholesky_projection_nystrom}) and its two Block-Raw/Range variants (Algorithm~\ref{alg:BR_nystrom_v2}).
We benchmark these methods and unpreconditioned CG on Gram systems arising in pETNN simulations of a 10D transport equation (Figure~\ref{fig:PCG_hyp}) and a 2D incompressible Navier--Stokes (NS) equation (Figure~\ref{fig:PCG_ns}), both considered in~\cite{kao2025petnns}.
Table~\ref{tab:Gram} reports the size and effective dimension of each Gram matrix.
For each $\lambda$, all methods solve $(G+\lambda I)x=b$ from a zero initial guess with a relative residual tolerance of $10^{-8}$ and a limit of $1200$ iterations.
In the benchmark figures, $\ell$ denotes the common local sketch rank $\ell_i$ in Algorithm~\ref{alg:BR_nystrom_v2}, so a Gram matrix with $d$ blocks has total sketch rank $d\ell$. The global preconditioner uses the same total sketch rank.

\begin{table}[htbp]
  \centering
  \caption{Matrix sizes and effective dimensions of the Gram systems.}
  \label{tab:Gram}
  \begin{tabular}{@{}lrrrrr@{}}
    \toprule
    Problem & Size ($N$) & $\lambda_1$ & $d_{\mathrm{eff}}(G,\lambda_1)$  & $\lambda_2$ & $d_{\mathrm{eff}}(G,\lambda_2)$ \\
    \midrule
    10D Transport & 7950 & $10^{-7}$ & 846.25 & $10^{-5}$ & 613.22 \\
    2D NS         & 3900 & $10^{-4}$ & 880.84 & $10^{-2}$ & 685.83 \\
    \bottomrule
  \end{tabular}
\end{table}
For both Gram matrices, the effective dimension at the tested regularization levels is substantially smaller than the matrix order, which motivates the use of low-rank Nystr\"om preconditioners.

In Figures~\ref{fig:PCG_hyp} and~\ref{fig:PCG_ns}, the panels in each row share the same CG baseline at fixed $\lambda$, and the iteration range is set separately for each sketch size to show the residual histories of the preconditioned methods.
Unpreconditioned CG reaches the iteration limit without meeting the tolerance on all four regularized systems.
We have the following observations.
\begin{itemize}
  \item For the transport problem, Block-Range reaches the tolerance in fewer iterations than Global and Block-Raw in all six tested settings.
  \item For the NS problem with $\lambda=10^{-4}$ and $\ell=128$, none of the three preconditioned methods reaches the tolerance within the iteration limit.
  \item For the NS problem with $\lambda=10^{-2}$, only Block-Range reaches the tolerance at $\ell=128$, whereas all three preconditioned methods reach it in six iterations at $\ell=384$.
\end{itemize}

\subsection{A 2D viscous Burgers equation}\label{subsec:Burgers}

To verify the effectiveness of the proposed initialization method, we consider the two-dimensional viscous Burgers equation with periodic boundary conditions \cite{chen2024teng},
\begin{equation}\label{eq:Burgers}
    \frac{\partial u}{\partial t} + u\left(\frac{\partial u}{\partial x_1} + \frac{\partial u}{\partial x_2}   \right) = \nu \Delta u, \quad \bm{x}\in [0, 2\pi)^2.
\end{equation}
We set $\nu=0.01$ and prescribe the anisotropic initial condition
\begin{equation*}
    u_{0}(x_1, x_2) = 0.01\left(e^{3\sin x_1 + \sin x_2} + e^{-3\sin x_1 + \sin x_2} - e^{3\sin x_1 - \sin x_2} - e^{-3\sin x_1 - \sin x_2}   \right).
\end{equation*}
Its four localized peaks and valleys generate propagating steep gradients under weak viscosity, challenging numerical resolution and stability.

Since no analytical solution is available, we compute a spectral reference solution $u_{\mathrm{Fourier}}$ \cite[Ch.~3]{canuto2007spectral}. We truncate at Fourier frequency $192$, evaluate $u_0$ on a $2048\times2048$ grid for the discrete Fourier transform, and integrate the Fourier coefficients with RK4 using $\Delta t=10^{-4}$.

We use a rank-$50$ TNN with four hidden layers of width $40$ per sub-network. To enforce periodicity, we encode each $x_i$ using the features $\bigl(\cos(mx_i)/m,\sin(mx_i)/m\bigr)_{m=1}^{6}$.
We compare Adam+L-BFGS with four Gauss--Newton initializations from Sections~\ref{subsec:baseline} and~\ref{subsec:proj_error}: GN minimizes $\mathcal{J}_1(\theta;0)$ in \eqref{eq:lsqnon}; GN+$L_2$ adds weight decay; GN+defect uses the defect-regularized direction; and GN+$L_2$+defect combines both regularizers. For each Gauss--Newton variant with regularization, we compute a single direction from its active regularization terms and project it onto the orthogonal complement of the fitting direction. We then normalize the fitting direction and the projected direction and combine them with the prescribed weight. The relative weight is $25$ for iterations $0$--$149$, $3$ for $150$--$269$, and zero for the final $30$ iterations; and the $L^2$ coefficient is $10^{-9}$ for iterations $0$--$100$ and zero thereafter. These weights were selected in a two-seed pilot using the fitting error, parameter norm, and pure defect, without using any subsequent evolution error.

To ensure a fair comparison, we evolve all initializations with explicit RK4 at $\Delta t=10^{-3}$, ensuring numerical ODE errors are subdominant to the projection defect. For all initializations, we test the same nine values of the evolution regularization parameter $\lambda$ in \eqref{eq:ODE}, from $10^{-12}$ to $10^{-4}$ in powers of ten.

\begin{figure}[htbp]
	\centering
	\includegraphics[width=\linewidth]{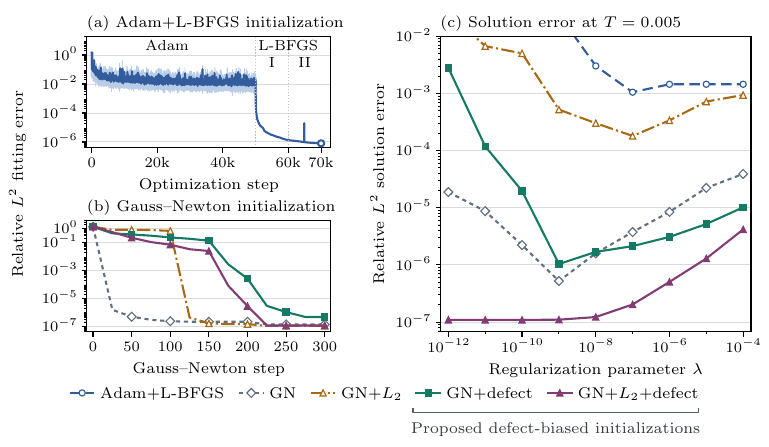}
    \caption{Initialization and short-time evolution for the 2D Burgers equation.
    Panels (a) and (b) show relative $L^2$ fitting errors with respect to $u_0$.
    Panel (c) shows relative $L^2$ errors against the Fourier reference at $T=0.005$ for completed runs.}
	\label{fig:three_ini_methods}
\end{figure}

\textbf{Adam+L-BFGS and Gauss--Newton baselines:} Adam+L-BFGS achieves a small initial fitting error but gives substantially larger errors after short-time evolution.
GN+$L_2$ also fits the initial condition accurately, yet its terminal error is larger than that of GN at the tested values of $\lambda$.

\textbf{Defect-regularized Gauss--Newton:} GN+$L_2$ and GN+$L_2$+defect both attain initial relative $L^2$ fitting errors of about $10^{-7}$.
At $\lambda=10^{-9}$, adding the defect term reduces the terminal relative $L^2$ error from $5.2\times10^{-4}$ to $1.1\times10^{-7}$.
GN+$L_2$+defect attains the smallest terminal error among completed runs at each tested $\lambda$.
GN+defect also improves on GN for some values of $\lambda$.

\begin{figure}[htbp]
	\centering
    \includegraphics[width=\linewidth]{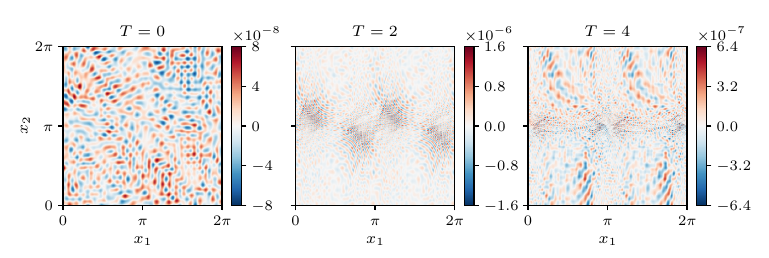}
    \caption{Pointwise difference $u_{\mathrm{TNN}}-u_{\mathrm{Fourier}}$ at $T=0,2,4$ for the GN+$L_2$+defect initialization. Each panel uses its own symmetric color scale.}
	\label{fig:long_time}
\end{figure}

To investigate long-term stability, we evolve the GN+$L_2$+defect initialization to $T=4$ with RK4, $\Delta t=5\times10^{-4}$, and fixed $\lambda=10^{-12}$ in \eqref{eq:ODE}. 
Figure~\ref{fig:long_time} shows the spatial distribution of the error at three times.
At $T=4$, the relative $L^2$ error is approximately $7.2\times10^{-7}$.

\subsection{A 2D2V Vlasov--Poisson system exhibiting weak Landau damping}

In this section, we verify our proposed dynamical low-rank parametric methods on a 2D2V VP system \eqref{eq:VP} exhibiting weak Landau damping. Following~\cite{WenNazarov2025}, we set the phase space to $\Omega = [0,4\pi]^2\times [-6,6]^2$ with initial data representing a superposition of two independent perturbation modes
\begin{equation*}
    f(0,x,v) = \frac{1}{2\pi}\exp\left(-\frac{|v|^2}{2} \right)\big(1+ \alpha \cos (0.5 x_1) + \alpha \cos (0.5x_2) \big),
\end{equation*}
where $\alpha=0.01$ is the amplitude of the perturbation.
Linearized Vlasov--Poisson theory predicts a damping rate of $\gamma=0.1533$, corresponding to an electric-field energy decay proportional to $e^{-2\gamma t}$ \cite{besse2003semilagrangian}.

Phase mixing can create progressively finer velocity scales even while the electric field decays, so damping by itself does not imply increasing separability of $f$. In these experiments, we employ a rank-$55$ TNN as the solution parametrization, with each sub-network comprising $4$ hidden layers of width $40$. 
Each spatial coordinate $x_i$ and velocity coordinate $v_i$ is represented by the trigonometric features $(\cos z,\sin z,\cos(2z)/2,\sin(2z)/2,\ldots,\cos(6z)/6,\sin(6z)/6)$.
For the spatial coordinates, the inputs are scaled to match the $4\pi$ period.
The same feature map is used on the truncated velocity domain, whose endpoints lie in the Maxwellian tail.

We evolve the TNN to $T=30$ using RK4 with $\Delta t=0.0025$, regularization parameter $\lambda=10^{-7}$, and Block-Range PCG with $768$ sketch vectors per block ($3072$ in total).
At each Runge--Kutta stage, we compute the self-consistent electric field using a $160$-term exponential-sum approximation of the inverse Laplacian, with one-dimensional FFTs applied separately to the spatial factors.
Spectral differentiation removes the zero mode, so only the mean-zero part of the numerical charge density contributes to the electric field.

For comparison, we compute a reference solution $f_{\mathrm{SLDG}}$ using a semi-Lagrangian discontinuous Galerkin (SLDG) solver~\cite{einkemmer2019sldg}. We use a phase-space grid of $16\times16\times64\times64$ cells in $(x_1,x_2,v_1,v_2)$, degree-five polynomials in each coordinate, and a time step of $\Delta t=1/320$.

\begin{figure}[htbp]
  \centering
  \includegraphics[width=\linewidth]{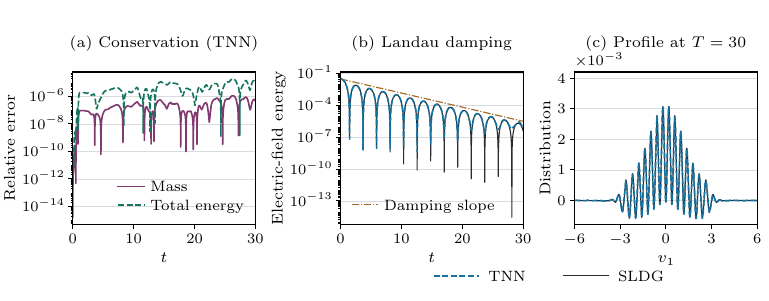}
  \caption{Weak Landau damping in the 2D2V Vlasov--Poisson system.
  Panel (a) shows the relative changes in TNN mass and total energy.
  Panel (b) compares the TNN and SLDG electric-field energies $\tfrac12\|E(t)\|_{L^2_x}^2$ and shows the theoretical damping slope.
  Panel (c) shows $f-M$ along $v_1$ at $T=30$, where $M(v)=(2\pi)^{-1}\exp(-|v|^2/2)$, with $x_1=2\pi$, $x_2=9\pi/8$, and $v_2=3/32$.}
  \label{fig:VP}
\end{figure}

Figure~\ref{fig:VP}(a) shows that the maximum relative drifts in TNN mass and total energy are approximately $1.13\times10^{-6}$ and $1.87\times10^{-5}$, respectively.
In Figure~\ref{fig:VP}(b), the TNN and SLDG electric-field energies show similar main peaks and decay trends, with visible differences near the later minima.
Figure~\ref{fig:VP}(c) compares the distributions along a $v_1$ slice at $T=30$ after subtracting the common Maxwellian background.
The two profiles have similar oscillatory structure, and their relative $L^2$ difference is about $1.5\%$ when normalized by the $L^2$ norm of the background-subtracted SLDG profile.

\begin{figure}[htbp]
  \centering
  \includegraphics[width=\linewidth]{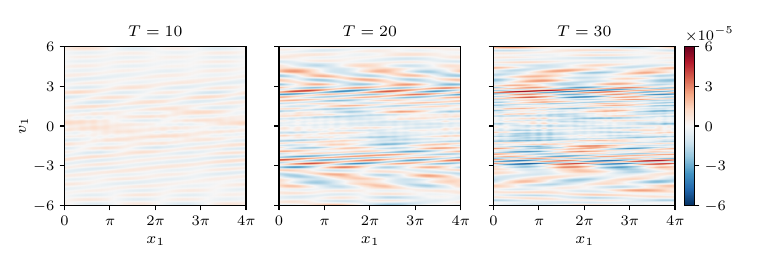}
  \caption{Pointwise difference $f_{\mathrm{TNN}}-f_{\mathrm{SLDG}}$ on the $(x_1,v_1)$ slice at $T=10,20,30$, with $x_2=9\pi/8$ and $v_2=3/32$.
  All three panels use the same symmetric color scale $[-6,6]\times10^{-5}$.}
  \label{fig:VP_difference}
\end{figure}

Figure~\ref{fig:VP_difference} shows the pointwise differences between the TNN and SLDG distributions on the $(x_1,v_1)$ slice at $T=10,20,30$.
At all three times, the TNN solution closely matches the fine-grid SLDG reference on the displayed slice, with maximum pointwise differences of order $10^{-5}$.

\section{Conclusion} \label{sec:conclusion}

The CTM exposes an exact algebraic feature of dynamical tensor parametrizations: every off-diagonal tangent Gram block factors through the linear readout columns of the corresponding diagonal block.  
At the same total sketch rank, the block-structured sketches reduce the overall setup work for both Block-Raw and Block-Range relative to the global SVD-free preconditioner.
In the Gram benchmarks, both methods remained competitive with the global method, and Block-Range often converged in fewer iterations.

For initialization, the analysis distinguishes the exact tangent projection defect from the residual produced by a regularized parameter velocity.  
In the Burgers experiment, incorporating this residual into the $L_2$-regularized Gauss--Newton initialization substantially reduced the short-time solution error at comparable initial fitting accuracy.
With this initialization, the relative $L^2$ error at $T=4$ was below $10^{-6}$.
A theory linking this local criterion to long-time error, and tests across ranks, seeds, and PDEs, remain open.

For nonlocal coupling, the exponential-sum Poisson construction gives a rank-at-most-$kp$ separated approximation with an explicit spectral and Fourier-truncation error decomposition.  
Using this construction to compute the self-consistent electric field, the 2D2V simulation reproduced the main peaks and decay trend of the electric-field energy in the weak Landau damping test.
The velocity profile at $T=30$ also captured the main oscillations seen in the SLDG reference.
Future work will examine rank growth in more strongly nonlinear regimes and compare computational costs with established dynamical low-rank solvers at matched accuracy.

\section*{Code and Data Availability}
All code and data used to generate the numerical results presented in this paper are publicly available at
\url{https://github.com/omega31415/tensor-parametric-pde-code}.

\section*{Acknowledgments}

The authors would like to thank Prof. Jin Zhao at Capital Normal University for insightful discussions and suggestions.

\bibliographystyle{siamplain}
\bibliography{references}
\end{document}


\maketitle

\noindent
This document contains supplementary materials for the paper ``Structure-exploiting dynamical tensor-parametric methods for evolutionary PDEs.'' The organization is as follows:

\begin{itemize}
    \item Section~\ref{app:TNN} includes a schematic diagram of the tensor neural network (TNN) as a key example of the canonical tensorial model (CTM).
    \item Section~\ref{app:CTM} proves the universality of CTMs.
    \item Section~\ref{app:deff} provides the proof of Proposition~\ref{prop:deff} on the perturbation bounds of the effective dimension of the Gram matrix.
    \item Section~\ref{app:adam_GN} provides the pseudocode for the two baseline algorithms considered in Section~\ref{sec:ini}, Adam+L-BFGS and Gauss--Newton with line search.
    \item Section~\ref{app:framework} extends the natural gradient discretization principle for iterative algorithms in Hilbert spaces to multi-output parametric classes and reveals the connection between Algorithm~\ref{alg:GN_ini} and natural gradient descent.
    \item Section~\ref{app:ini} provides the pseudocode (Algorithm~\ref{alg:GN_ini}) for defect-guided initialization in Section~\ref{sec:ini}.
    \item Section~\ref{app:low_rank} provides the detailed proofs of the results in Section~\ref{subsec:low_rank_P} on constructing efficient variable-separated representations of the inverse Laplacian. It also benchmarks the periodic Poisson solver on three families of charge-neutral, variable-separated sources. At comparable accuracy, the number of terms in the separated approximation is much smaller than the number of nonzero modes retained in the Fourier expansion.
    \item Section~\ref{app:elliptic} generalizes the variable-separated solution of the Poisson equation to a class of elliptic problems; the resulting solution is also free from the curse of dimensionality.
\end{itemize}

\section{TNNs as examples of CTMs} \label{app:TNN}

The shared-parameter formulation in CTMs \eqref{eq:CTM} is motivated by TNN architectures, in which each sub-network is evaluated once per coordinate direction and all rank components are read out through a single output layer. 

\begin{figure}[ht!]
    \centering
\includegraphics[width=.75\linewidth]{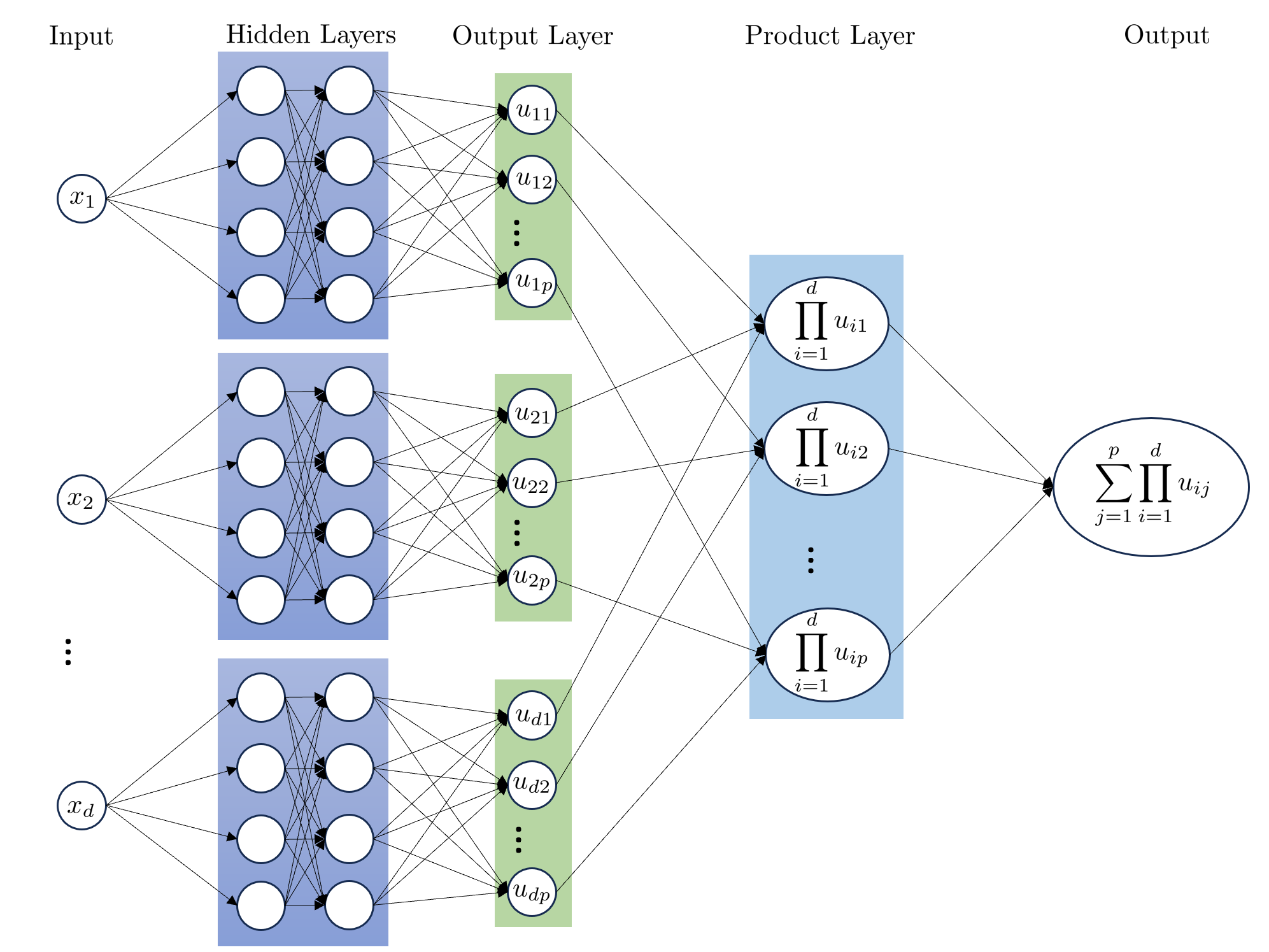}
    \caption{Schematic diagram of the TNN. The TNN consists of $d$ sub-networks, one for each spatial dimension. The $i$th sub-network is a fully connected neural network with input $x_i$ and output $(u_{i1}, u_{i2}, \dots, u_{ip})$. If the hidden layers of each sub-network are of width $n_{w}$ and depth $n_{d}$, then the numbers of linear and nonlinear parameters scale as $O(n_{w}pd)$ and $O(n_{w}^2n_{d}d)$, respectively, and both grow linearly with $d$.}
    \label{fig:TNN}
\end{figure}

Let $h(\cdot, \beta)$ be the feature extractor mapping a scalar input to an $n_{w}$-dimensional deep latent feature space---equivalently, a deep neural network of width $n_{w}$ with the output layer removed. The parameters $\beta$ comprise all trainable network parameters except the output weights. As a result, $(\varphi_{i1}, \dots, \varphi_{ip})$ in \eqref{eq:CTM} corresponds to the $p$-dimensional output of the sub-network associated with $x_i$, with output weights $\alpha_i = (\alpha_{ijk})_{1\le j\le p, 1\le k\le n_{w}}$. Thus, the CTM yields a TNN such that $(\alpha_i, \beta_i)$ constitutes the complete set of trainable parameters for the $i$th sub-network. Figure~\ref{fig:TNN} shows a schematic diagram of the resulting TNN.

\section{The universality of CTMs} \label{app:CTM}

The CTM generalizes TNNs to a much broader parametric function class while maintaining the key variable-separated structure. This compatibility ensures that methods originally designed for TNNs, including pETNNs, remain applicable to the CTM. By the same argument as for the universality of TNNs in \cite{wang2023tensor}, the CTM also inherits the approximation capabilities of $\mathcal{H}$.

Let $\Omega_{i}\subseteq\mathbb{R}$, $i=1,\dots,d$, be bounded open intervals. Set $\Omega=\Omega_{1}\times\cdots\times\Omega_{d}$, and let $L^{2}(\Omega_{i})$, $L^{2}(\Omega)$ denote the usual Lebesgue spaces with norms $\norm{\cdot}_{L^{2}(\Omega_{i})}$, $\norm{\cdot}_{L^{2}(\Omega)}$. We assume that the scalar linear readouts of the hypothesis class $\mathcal{H}$ are dense in $L^{2}(\Omega_i)$ for each $i$. That is, for every $g\in L^{2}(\Omega_{i})$ and every $\delta>0$ there
exist $n\in\mathbb{N}$, coefficients $\alpha_{i1}, \dots, \alpha_{in}\in\mathbb{R}$ and parameters $\beta_{i}$ such that $h_{k}(\cdot;\beta_{i})\in L^{2}(\Omega_{i})$ and
\begin{equation}\label{eq:1D}
  \left\|\, g - \sum_{k=1}^{n}\alpha_{ik}\; h_{k}(\cdot\,;\beta_{i})
  \right\|_{L^{2}(\Omega_{i})} \leq \delta.
\end{equation}
We also assume that finitely many feature blocks from the class can be concatenated to form a wider block in the same class. For fully connected feedforward networks of the same depth with componentwise activations, this follows by placing the networks in parallel. Then, the resulting CTM ansatz is universal in $L^{2}(\Omega)$.

\begin{proposition}[Universality of CTMs] \label{prop:CTM}
For every $f\in L^{2}(\Omega)$ and every $\epsilon >0$ there exist a rank $p\in\mathbb{N}$,
widths $n_{1},\dots,n_{d}\in\mathbb{N}$, nonlinear parameters $\bm{\beta}=(\beta_{1},\dots,\beta_{d})$ and linear coefficients $\bm{\alpha}=(\alpha_{ijk})$ such that the CTM \eqref{eq:CTM} satisfies
\begin{equation*}
  \bigl\| f - \Phi(\cdot\,;\bm{\alpha},\bm{\beta}) \bigr\|_{L^{2}(\Omega)}
  \;\le\; \epsilon .
\end{equation*}
In other words, the union over $p$ of all rank-$p$ CTMs is dense in the tensor product space
$L^{2}(\Omega)=L^{2}(\Omega_{1}) \otimes\cdots\otimes L^{2}(\Omega_{d})$.
\end{proposition}

If the hypothesis class $\mathcal{H}$ is dense in $H^{m}(\Omega_i)$ instead, a CTM density result in $H^{m}(\Omega)$ follows along the same lines. Proposition~\ref{prop:CTM} is a qualitative density result and provides no bound on the rank $p$ or the number of components $n_i$ in terms of $\epsilon$. Quantitative results, such as rank-accuracy relations, require regularity assumptions on the target function and error bounds for the hypothesis class. Since the present work focuses on introducing CTM as the target parametric model for Gram matrix structure analysis and preconditioner design, we leave such quantitative investigations to future work.

We follow the same strategy as in the proof of the universality of TNNs~\cite{wang2023tensor} and proceed in three steps: density of separable functions in the tensor product space, simultaneous approximation of finite one-dimensional targets by one shared hypothesis function class, and a telescoping perturbation estimate for products of $L^2$-functions. Notation is local to this section.

Recall the elementary-tensor notation: for $u_{i}\in L^{2}(\Omega_{i})$,
\begin{equation*}
  (u_{1}\otimes\cdots\otimes u_{d})(x)
  \coloneqq \prod_{i=1}^{d} u_{i}(x_{i})
  \in L^{2}(\Omega),
  \quad
  \norm{u_{1}\otimes\cdots\otimes u_{d}}_{L^{2}(\Omega)}
  = \prod_{i=1}^{d}\norm{u_{i}}_{L^{2}(\Omega_{i})},
\end{equation*}
where membership and the norm identity follow from Fubini's theorem. A function is called separable if it is an elementary tensor, and we denote by $\mathcal{S} \coloneqq \spa\{u_{1}\otimes\cdots\otimes u_{d}: u_{i}\in L^{2}(\Omega_{i})\}$ the span of elementary tensors, which is dense in $L^2(\Omega)$. The canonical map
$u_{1}\otimes\cdots\otimes u_{d}\mapsto \prod_{i=1}^{d}u_{i}(x_{i})$
extends to a unitary isomorphism
\[
  L^{2}(\Omega_{1})\,\widehat{\otimes}\,\cdots\,\widehat{\otimes}\,
  L^{2}(\Omega_{d})
  \cong
  L^{2}(\Omega_{1}\times\cdots\times\Omega_{d}),
\]
where $\widehat{\otimes}$ denotes the Hilbert space tensor product (see, e.g., \cite[Example~4.72]{HackbuschTensor}). We need the following technical lemmas.

\begin{lemma}\label{lem:shared}
Let $\{g_{1},\dots,g_{p}\}\subset L^{2}(\Omega_i)$ and $\delta>0$. Under the one-dimensional approximation and concatenation assumptions, there exist a width $n$ and a single feature block $h(\cdot;\beta)$ such that for each $j=1,\dots,p$ there are coefficients $\{a_{jk}\}_{k=1}^{n}$ with
\begin{equation}\label{eq:shared}
  \Bigl\|g_j-\sum_{k=1}^{n}a_{jk}\,h_k(\cdot;\beta)\Bigr\|_{L^2(\Omega_i)}\le\delta.
\end{equation}
\end{lemma}

\begin{proof}
For each $j$, \eqref{eq:1D} gives a feature block $h(\cdot;\beta^{(j)})$ of width $n_j$ and coefficients $\{\alpha^{(j)}_k\}_{k=1}^{n_j}$ such that
\[
  \Bigl\|g_j-\sum_{k=1}^{n_j}\alpha^{(j)}_k\,h_k(\cdot;\beta^{(j)})\Bigr\|_{L^2(\Omega_i)}\le\delta.
\]
By the concatenation assumption, these blocks form a single block $h(\cdot;\beta)$ of width $n=\sum_{j=1}^{p}n_j$. For each $j$, extend its readout by zeros outside the corresponding block. The resulting coefficients satisfy \eqref{eq:shared} because the readout gives the same approximating function as before concatenation.
\end{proof}

Lemma~\ref{lem:shared} is the key point where the parameter-sharing
structure of the CTM \eqref{eq:CTM} is accommodated: a single hypothesis
block $h(\cdot;\beta_{i})$ of width $n$ serves \emph{all} $p$ factors
$\varphi_{i1},\dots,\varphi_{ip}$ in dimension $i$, the individual factors
being selected through the linear coefficients $\alpha_{ijk}$ alone. The
price is the enlargement of the width, $n=\sum_{j}n_{j}$, with no
loss in the approximation tolerance.

\begin{lemma}[Perturbation of products]\label{lem:telescope}
Let $u_{i},v_{i}\in L^{2}(\Omega_{i})$ with
$\norm{u_{i}-v_{i}}_{L^{2}(\Omega_{i})}\le\delta_{i}$, $i=1,\dots,d$.
Then
\begin{equation}\label{eq:telescope}
  \left\| u_{1}\!\otimes\!\cdots\!\otimes\! u_{d}
        \!-\! v_{1}\!\otimes\!\cdots\!\otimes\! v_{d} \right\|_{L^{2}(\Omega)}
  \leq
  \sum_{i=1}^{d}
\left(\prod_{\ell<i}\norm{u_{\ell}}_{L^{2}(\Omega_{\ell})}\right)
  \delta_{i}
\left(\prod_{\ell>i}\left(\norm{u_{\ell}}_{L^{2}(\Omega_{\ell})}+\delta_{\ell}\right)\right),
\end{equation}
where all norms on the right are in the respective factor spaces.
\end{lemma}

\begin{proof}
Telescoping in the tensor algebra,
\[
  \bigotimes_{\ell=1}^{d} u_{\ell} - \bigotimes_{\ell=1}^{d} v_{\ell}
  = \sum_{i=1}^{d}
    u_{1}\otimes\cdots\otimes u_{i-1}
    \otimes (u_{i}-v_{i})
    \otimes v_{i+1}\otimes\cdots\otimes v_{d},
\]
with the convention that empty products are omitted. Taking norms on both sides and applying the triangle inequality, we bound the left-hand side by a telescoping sum. The multiplicativity of the tensor product norm,
\begin{equation*}
    \norm{\otimes_{\ell} w_{\ell}}_{L^{2}(\Omega)} = \prod_{\ell} \norm{w_{\ell}}_{L^{2}(\Omega_{\ell})},
\end{equation*}
allows us to factorize each term. Finally, the triangle inequality together with the approximation bound $\norm{u_{\ell} - v_{\ell}}_{L^{2}(\Omega_{\ell})} \le \delta_{\ell}$ yields
\begin{equation*}
    \norm{v_{\ell}}_{L^{2}(\Omega_{\ell})} \le \norm{u_{\ell}}_{L^{2}(\Omega_{\ell})} + \norm{u_{\ell} - v_{\ell}}_{L^{2}(\Omega_{\ell})} \le \norm{u_{\ell}}_{L^{2}(\Omega_{\ell})} + \delta_{\ell},
\end{equation*}
and combining these estimates gives \eqref{eq:telescope}.
\end{proof}

Now we are ready to prove the universality of CTM.
\begin{proof}[Proof of Proposition~\ref{prop:CTM}]  

\noindent\emph{Step 1: separable approximation.}
Since $\mathcal{S}$ is dense in $L^{2}(\Omega)$, there exist $p\in\mathbb{N}$ and functions
$g_{ij}\in L^{2}(\Omega_{i})$, such that
the finite sum of separable functions
\[
  S(\bm{x})\coloneqq\sum_{j=1}^{p} g_{1j}(x_{1})\cdots g_{dj}(x_{d})
  =\sum_{j=1}^{p}\bigotimes_{i=1}^{d} g_{ij}
\]
satisfies
\begin{equation}\label{eq:step1}
  \norm{f-S}_{L^{2}(\Omega)}\le\frac{\epsilon}{2}.
\end{equation}
Any scalar weights in front of the elementary tensors can be absorbed into, say, the first factor $g_{1j}$. Deleting vanishing terms and splitting factors if necessary, we may assume that every remaining term in $S$ contains no identically zero factor, so that
\begin{equation*}
    M\coloneqq\max_{i,j}\norm{g_{ij}}_{L^{2}(\Omega_i)}>0.
\end{equation*}

\noindent\emph{Step 2: factorwise approximation with shared blocks.}
Choose
\begin{equation}\label{eq:delta}
  \delta \coloneqq
  \min\left\{ 1,\;
  \frac{\epsilon}{2\,p\,d\,(M+1)^{\,d-1}} \right\}.
\end{equation}
For each dimension $i$, apply Lemma~\ref{lem:shared} to the finite family
$\{g_{ij}\}_{j=1}^{p}\subseteq L^{2}(\Omega_{i})$ with tolerance $\delta$ in \eqref{eq:delta}: there exist a width $n_{i}$, a parameter tuple
$\beta_i$, and coefficients
$\{\alpha_{ijk}\}_{k=1}^{n_{i}}$ such that, with
\begin{equation*}
  \varphi_{ij}(x_{i})\coloneqq
  \sum_{k=1}^{n_{i}}\alpha_{ijk}\,h_{k}(x_{i};\beta_i),
\end{equation*}
one has
\begin{equation*}
  \norm{\varphi_{ij}-g_{ij}}_{L^{2}(\Omega_{i})}\le\delta,
  \quad i=1,\dots,d,\ j=1,\dots,p.
\end{equation*}
Note that for fixed $i$ all $p$ factors $\varphi_{i1},\dots,\varphi_{ip}$
are built from the \emph{same} hypothesis block
$h(\cdot;\beta_{i})$, exactly as required by the CTM structure
\eqref{eq:CTM}.

\noindent\emph{Step 3: error propagation through the products.}
Define
\[
\Phi(\bm{x})\coloneqq\sum_{j=1}^{p}\prod_{i=1}^{d}\varphi_{ij}(x_{i}),
\]
which is precisely a rank-$p$ CTM with widths $n_{i}$ and parameters $(\alpha,\beta)$. For each $j$,
Lemma~\ref{lem:telescope} with $\delta_{i}=\delta$, together with
$\prod_{\ell<i}\norm{g_{\ell j}}\le M^{\,i-1}\le(M+1)^{\,i-1}$ and
$\prod_{\ell>i}\left(\norm{g_{\ell j}}+\delta\right)
\le(M+\delta)^{\,d-i}\le(M+1)^{\,d-i}$ yields
\begin{equation*}
  \left\| \bigotimes_{i=1}^{d}g_{ij}
        - \bigotimes_{i=1}^{d}\varphi_{ij} \right\|_{L^{2}(\Omega)}
  \le \sum_{i=1}^{d} M^{\,i-1}\,\delta\,(M+1)^{\,d-i}
  \le d\,(M+1)^{\,d-1}\,\delta
  \le \frac{\epsilon}{2p}.
\end{equation*}
Summing over
$j=1,\dots,p$,
\begin{equation}\label{eq:step4}
  \norm{S-\Phi}_{L^{2}(\Omega)}
  \le \sum_{j=1}^{p}
      \left\| \bigotimes_{i}g_{ij}-\bigotimes_{i}\varphi_{ij}
      \right\|_{L^{2}(\Omega)}
  \le p\cdot\frac{\epsilon}{2p}=\frac{\epsilon}{2}.
\end{equation}
Combining \eqref{eq:step1} and \eqref{eq:step4},
\[
  \norm{f-\Phi(\cdot\,;\alpha,\beta)}_{L^{2}(\Omega)}
  \le \norm{f-S}_{L^{2}(\Omega)}+\norm{S-\Phi}_{L^{2}(\Omega)}
  \le \frac{\epsilon}{2}+\frac{\epsilon}{2}=\epsilon.
\]
\end{proof}

\section{Proof of Proposition~\ref{prop:deff}}\label{app:deff}

Let $\succeq$ denote the Loewner partial order on real symmetric matrices, i.e., $A \succeq B$ if and only if $A-B$ is positive semidefinite. By Weyl's monotonicity theorem, $A \succeq B$ implies $d_{\mathrm{eff}}(A, \lambda) \geq d_{\mathrm{eff}}(B, \lambda)$, since the function $x \mapsto x/(x+\lambda)$ is monotone increasing for $x \geq 0$ and the eigenvalues satisfy $\lambda_i(A) \geq \lambda_i(B)$ when arranged in non-increasing order. Throughout this section, $G$ denotes the Gram matrix and $G=D+E$ its block-diagonal/off-diagonal splitting.

To bound $d_{\mathrm{eff}}(G,\lambda)$, observe that $D+|E| \succeq G$. Indeed, $G = D+E$ and $|E|-E = Q(|\Lambda|-\Lambda)Q^{\top} \succeq 0$, so $D+|E|-G = |E|-E \succeq 0$. Applying the monotonicity of $d_{\mathrm{eff}}$ yields
\begin{equation*}
    d_{\mathrm{eff}}(G,\lambda) \leq d_{\mathrm{eff}}(D+|E|,\lambda).
\end{equation*}
It remains to bound $d_{\mathrm{eff}}(D+|E|,\lambda)$. Let $M = D+|E|+\lambda I$. Since $M \succeq D+\lambda I$, we have $(D+\lambda I)^{-1} \succeq M^{-1}$; likewise $(|E|+\lambda I)^{-1} \succeq M^{-1}$. Therefore
\begin{align*}
    d_{\mathrm{eff}}(D+|E|,\lambda)
    &= \operatorname{tr}\bigl((D+|E|)M^{-1}\bigr) = \operatorname{tr}(DM^{-1}) + \operatorname{tr}(|E|M^{-1}) \\
    &\leq \operatorname{tr}\bigl(D(D+\lambda I)^{-1}\bigr) + \operatorname{tr}\bigl(|E|(|E|+\lambda I)^{-1}\bigr) = d_{\mathrm{eff}}(D,\lambda) + d_{\mathrm{eff}}(|E|,\lambda).
\end{align*}
Hence, $d_{\mathrm{eff}}(G,\lambda) - d_{\mathrm{eff}}(D,\lambda)
\leq d_{\mathrm{eff}}(|E|,\lambda)$.

For the converse inequality, observe that $G+|E| \succeq D$, since
\[
G+|E|-D = E+|E| = Q(\Lambda+|\Lambda|)Q^{\top} \succeq 0.
\]
Applying the monotonicity of $d_{\mathrm{eff}}$ and the preceding argument with $G$ in place of $D$ gives
$$d_{\mathrm{eff}}(D,\lambda)
\leq d_{\mathrm{eff}}(G+|E|,\lambda) 
\leq d_{\mathrm{eff}}(G,\lambda) + d_{\mathrm{eff}}(|E|,\lambda).$$
Therefore, $d_{\mathrm{eff}}(D,\lambda) - d_{\mathrm{eff}}(G,\lambda)
\leq d_{\mathrm{eff}}(|E|,\lambda)$. Combining the two bounds gives the perturbation estimate.

Finally, $d_{\mathrm{eff}}(|E|,\lambda) \leq \rank(|E|) = \rank(E) \leq dnp$, where the rank bound follows from the column-space inclusion \eqref{eq:inclusion} and the rank bound \eqref{eq:rankbound}. Identity \eqref{eq:deff_D} is immediate from the block-diagonal structure of $D$, since $(D+\lambda I)^{-1} = \operatorname{diag}((G_{11}+\lambda I)^{-1},\dots,(G_{dd}+\lambda I)^{-1})$ and the trace decomposes accordingly.

\section{Pseudocode: Adam + L-BFGS and Gauss--Newton with line search} \label{app:adam_GN}

We report the pseudocode of the two baseline optimization methods from Section~\ref{subsec:baseline}: Algorithm~\ref{alg:adam_lbfgs} (Adam+L-BFGS) and Algorithm~\ref{alg:GN_line_search} (Gauss--Newton with line search). The loss function formulation profoundly affects the convergence behavior of the Adam optimizer~\cite{UrbanStefanouPons2025}. Let $L(\theta) = \frac{1}{2}\| \Phi(\cdot; \theta) - u_0\|_{L^2(\Omega)}^{2}$ denote the $L^{2}$ loss in \eqref{eq:lsqnon}. In the Burgers experiment, both Adam and L-BFGS minimize the logarithm of the initial-data fitting loss $L$.

\begin{algorithm}
\caption{Adam + L-BFGS for \eqref{eq:lsqnon}}
\label{alg:adam_lbfgs}
\begin{algorithmic}[1]
\REQUIRE Initial guess $\theta_0$, max Adam iterations $K_{\mathrm{Adam}}$, max L-BFGS iterations $K_{\mathrm{LBFGS}}$, Adam hyperparameters $(\beta_1, \beta_2, \eta)$, L-BFGS memory size $M$
\STATE \COMMENT{Stage I: Adam warm-up}
\STATE \COMMENT{Here the squaring, division, and square root of vectors are understood elementwise.}
\STATE $k \leftarrow 0$, $m_0 \leftarrow 0$, $v_0 \leftarrow 0$
\WHILE{$k < K_{\mathrm{Adam}}$}
    \STATE $g_k \leftarrow \nabla_{\theta}L(\theta_k)/ L(\theta_k)$ \COMMENT{Gradient of the log loss}
    \STATE $m_{k+1} \leftarrow \beta_1 m_k + (1-\beta_1) g_k$
    \STATE $v_{k+1} \leftarrow \beta_2 v_k + (1-\beta_2) g_k^2$
    \STATE $\hat{m} \leftarrow m_{k+1} / (1-\beta_1^{k+1})$
    \STATE $\hat{v} \leftarrow v_{k+1} / (1-\beta_2^{k+1})$
    \STATE $\theta_{k+1} \leftarrow \theta_k - \eta \cdot \hat{m} / (\sqrt{\hat{v}} + \mathrm{eps})$
    \STATE $k \leftarrow k + 1$
\ENDWHILE
\STATE $\theta_{\mathrm{warm}} \leftarrow \theta_k$
\STATE \COMMENT{Stage II: L-BFGS refinement}
\STATE Initialize L-BFGS with memory buffer of size $M$
\STATE $k \leftarrow 0$, $\theta_k \leftarrow \theta_{\mathrm{warm}}$, $g_k \leftarrow \nabla_{\theta} L(\theta_k)/ L(\theta_k)$ \COMMENT{Gradient of the log loss}
\WHILE{$k < K_{\mathrm{LBFGS}}$ and not converged}
    \STATE Compute search direction $p_k = -H_{k}g_{k}$ by the two-loop L-BFGS recursion approximating the inverse Hessian~\cite[Ch.~7]{NocedalWright2006}
    \STATE Set $\alpha_k$ using the prescribed learning rate for the current L-BFGS stage
    \STATE $\theta_{k+1} \leftarrow \theta_k + \alpha_k p_k$
\STATE $g_{k+1} \leftarrow \nabla_{\theta} L(\theta_{k+1})/ L(\theta_{k+1})$ \COMMENT{Gradient of the log loss}
\STATE $s_k \leftarrow \alpha_k p_k$, $y_k \leftarrow g_{k+1} - g_k$
\STATE Store $(s_k, y_k)$ in memory buffer
    \STATE $k \leftarrow k + 1$
\ENDWHILE
\RETURN $\theta_k$
\end{algorithmic}
\end{algorithm}

\begin{algorithm}
\caption{Gauss--Newton with line search for \eqref{eq:lsqnon}}
\label{alg:GN_line_search}
\begin{algorithmic}[1]
\REQUIRE Initial guess $\theta_0$, 
         tolerance $\varepsilon > 0$, max iterations $K$, 
         regularization parameter $\lambda\geq 0$, line search parameters $c, \rho \in (0,1)$
\ENSURE Initialization of the parametric model $\Phi(\bm{x}; \theta_{k})$
\STATE $k \leftarrow 0$
\REPEAT
    \STATE Evaluate residual $r_k \leftarrow u_{0}-\Phi(\cdot;\theta_k)$
    \STATE Evaluate Jacobian $J_k \leftarrow \nabla_{\theta} \Phi(\cdot;\theta_k)$
    \STATE Compute the Gram matrix $G(\theta_k)$ and gradient $g_{k}$ in \eqref{eq:norma_eq} 
    \STATE Solve the normal equation for the update direction $\delta \theta_{k} \leftarrow -(G(\theta_{k}) + \lambda I)^{-1}g_{k}$ 
    \STATE \COMMENT{Line search along $\delta\theta_k$ (In practice, we also realize the step via a direct search on a logarithmic grid~\cite{jnini2025gauss})}
    \STATE $\alpha \leftarrow 1$
    \WHILE{$\mathcal{J}_{1}(\theta_k + \alpha \delta\theta_k) > \mathcal{J}_{1}(\theta_k) + c\, \alpha \nabla^{\top}_{\theta}\mathcal{J}_{1}(\theta_k) \delta\theta_k $}
        \STATE $\alpha \leftarrow \rho \, \alpha$
    \ENDWHILE
    \STATE Update $\theta_{k+1} \leftarrow \theta_k + \alpha \delta\theta_k$
    \STATE $k \leftarrow k + 1$
\UNTIL{$\|\theta_{k}-\theta_{k-1}\| < \varepsilon$ \OR $k \geq K$}
\RETURN $\theta_k$
\end{algorithmic}
\end{algorithm}

\section{A Unified Discretization Framework for Multi-Output Parametric Classes}
\label{app:framework}

We extend the discretization principle for iterative algorithms in Hilbert spaces \cite{pmlr-v235-muller24d} to objective functions that depend on \emph{several} parametric functions sharing a common parameter. This covers, in particular, the projection defect $\mathcal{J}_{2}(\theta)$ \eqref{eq:proj_error}, in which the loss involves the gradient with respect to the parameters, $\nabla_{\theta}\Phi(\cdot;\theta)$, rather than the parametrization $\Phi(\cdot;\theta)$ alone.

Let $\Theta\subseteq\mathbb{R}^{N}$ be an open parameter domain, let $\Hcal_{1},\dots,\Hcal_{m}$ be Hilbert spaces, and introduce the weighted
product space
\begin{equation}
\label{eq:productH}
\Hcal = \Hcal_{1}\times\cdots\times\Hcal_{m},
\quad
\langle \bm{u},\bm{v}\rangle_{\Hcal}
= \sum_{i=1}^{m}\omega_{i}\,
  \langle u_{i},v_{i}\rangle_{\Hcal_{i}},
\end{equation}
where $\bm{u}=(u_{1},\dots,u_{m})$,
$\bm{v}=(v_{1},\dots,v_{m})$, and $\omega_{i}>0$.
Throughout this section, $n$ denotes the iteration counter, $a,b\in\{1,\dots,N\}$ label parameter components, and $i\in\{1,\dots,m\}$ labels the components of the product space. We consider a parametric class of vector-valued functions
\begin{equation*}
\Mcal
= \bigl\{
    \bm{u}(\cdot;\theta)
    :=
    \bigl(u_{1}(\cdot;\theta),\dots,u_{m}(\cdot;\theta)\bigr)
    \;:\;
    \theta\in\Theta
  \bigr\}
\subseteq\Hcal,
\end{equation*}
where all $m$ components are parametrized by the same parameter $\theta$. We assume that the parametrization
\begin{equation*}
\Pcal:\Theta\to\Mcal\subseteq\Hcal,
\quad
\theta\mapsto\bm{u}(\cdot;\theta)
\end{equation*}
is twice continuously differentiable, and define the generalized tangent space
of $\Mcal$ at $\Pcal(\theta)$ by
\begin{equation}
\label{eq:tangent}
\Range\bigl(D\Pcal(\theta)\bigr) 
= 
\spa\bigl\{
  \partial_{\theta_{1}}\Pcal(\theta),
  \dots,
  \partial_{\theta_{N}}\Pcal(\theta)
\bigr\}
\subseteq\Hcal,
\end{equation}
where $\partial_{\theta_{a}}\Pcal(\theta)
=
\bigl(
  \partial_{\theta_{a}}u_{1}(\cdot;\theta),
  \dots,
  \partial_{\theta_{a}}u_{m}(\cdot;\theta)
\bigr)^{\top}$. The tangent vectors are thus vector-valued, and their generators
$\partial_{\theta_{1}}\Pcal(\theta),\dots,\partial_{\theta_{N}}\Pcal(\theta)$
may be linearly dependent.

Consider an unconstrained minimization problem posed on the product space,
\begin{equation}
\label{eq:minE}
\min_{\bm{u}\in\Hcal}E(\bm{u}),
\quad
E:\Hcal\to\mathbb{R},
\end{equation}
with $E$ differentiable, and a generic iterative scheme in function space,
\begin{equation}
\label{eq:fsiter}
\bm{u}^{(n+1)}
=
\bm{u}^{(n)}+\eta_{n}\bm{d}^{(n)},
\quad
\bm{d}^{(n)}
=
-T_{\bm{u}^{(n)}}^{-1}
  \bigl(DE(\bm{u}^{(n)})\bigr),
\end{equation}
where $T_{\bm{u}}:\Hcal\to\Hcal^{*}$ is an invertible linear map prescribed
by the concrete algorithm. For $\bm{v},\bm{z}\in\Hcal$, define the associated
bilinear form
\begin{equation*}
[\bm{v},\bm{z}]_{T_{\bm{u}}}
:=
\langle T_{\bm{u}}\bm{v},\bm{z}
\rangle_{\Hcal^{*},\Hcal},
\quad
\|\bm{v}\|_{T_{\bm{u}}}^{2}
:=
[\bm{v},\bm{v}]_{T_{\bm{u}}},
\end{equation*}
where $\langle\cdot,\cdot\rangle_{\Hcal^{*},\Hcal}$ denotes the duality
pairing. If $T_{\bm{u}}$ is symmetric and positive definite, then
$[\cdot,\cdot]_{T_{\bm{u}}}$ is an inner product; otherwise, the quadratic
form above and the least-squares problem below are understood formally.
The operator $T_{\bm{u}}$ encodes the local geometry in which the
function-space update is measured and thereby specifies the algorithm:
the Riesz map of the $\Hcal$-inner product yields gradient descent,
the Hessian $D^{2}E(\bm{u})$ yields Newton's method, and a problem-adapted
metric operator (such as an $L^{2}$- or energy-metric Riesz map, or a Fisher
information operator) yields the corresponding natural-gradient method.

Corresponding to \eqref{eq:minE}, define the loss in parameter space by
\begin{equation*}
L:\Theta\to\mathbb{R},
\quad
L(\theta)=E\bigl(\Pcal(\theta)\bigr),
\end{equation*}
and seek an update
\begin{equation*}
\theta^{(n+1)}
=
\theta^{(n)}+\eta_{n}v^{(n)}
\end{equation*}
such that $\Pcal(\theta^{(n)})\approx\bm{u}^{(n)}$. Taylor expansion gives
\begin{equation*}
\Pcal\bigl(\theta^{(n)}+\eta_{n}v\bigr)
=
\Pcal(\theta^{(n)})
+\eta_{n}D\Pcal(\theta^{(n)})v
+O\bigl(\eta_{n}^{2}\|v\|_{\mathbb{R}^{N}}^{2}\bigr).
\end{equation*}
For the following least-squares derivation, assume that $T_{\bm{u}}$ is symmetric and positive definite.
Matching the linearized parameter update to the function-space direction then gives
\begin{equation}
\label{eq:lsq}
v^{(n)}
\in
\arg\min_{v\in\mathbb{R}^{N}}\;
\frac{1}{2}
\bigl\|
  D\Pcal(\theta^{(n)})v-\bm{d}^{(n)}
\bigr\|_{T_{\Pcal(\theta^{(n)})}}^{2}.
\end{equation}
Computing the normal equations of \eqref{eq:lsq} yields
\begin{equation*}
G(\theta^{(n)})v^{(n)}
=
-\nabla L(\theta^{(n)}),
\quad
v^{(n)}
=
-G(\theta^{(n)})^{\dagger}\nabla L(\theta^{(n)}),
\end{equation*}
and hence the discretized parameter update
\begin{equation}
\label{eq:update}
\theta^{(n+1)}
=
\theta^{(n)}
-\eta_{n}G(\theta^{(n)})^{\dagger}
  \nabla L(\theta^{(n)}).
\end{equation}
Here $G(\theta)\in\mathbb{R}^{N\times N}$ is the Gram matrix with entries
\begin{equation*}
G(\theta)_{ab}
=
\bigl[
  \partial_{\theta_{a}}\Pcal(\theta),
  \partial_{\theta_{b}}\Pcal(\theta)
\bigr]_{T_{\Pcal(\theta)}}
=
\bigl\langle
  T_{\Pcal(\theta)}\partial_{\theta_{a}}\Pcal(\theta),
  \partial_{\theta_{b}}\Pcal(\theta)
\bigr\rangle_{\Hcal^{*},\Hcal},
\quad
a,b=1,\dots,N,
\end{equation*}
and $G(\theta)^{\dagger}$ denotes a pseudo-inverse satisfying
$G(\theta)G(\theta)^{\dagger}G(\theta)=G(\theta)$.

To exploit the product structure, take $T_{\bm{u}}$ to be block diagonal
\begin{equation*}
T_{\bm u}=\operatorname{diag}\bigl(T_{1,\bm u},\dots,T_{m,\bm u}\bigr),\quad T_{i,\bm u}:\Hcal_i\to\Hcal_i^{*},
\end{equation*}
with the weights $\omega_i$ carried by the inner product \eqref{eq:productH}. Then the Gram matrix admits the additive decomposition
\begin{equation}
\label{eq:gramdecomp}
G(\theta)
=
\sum_{i=1}^{m}\omega_{i}G^{[i]}(\theta),
\quad
G^{[i]}(\theta)_{ab}
=
\bigl\langle
  T_{i,\Pcal(\theta)}
  \partial_{\theta_{a}}u_{i}(\cdot;\theta),
  \partial_{\theta_{b}}u_{i}(\cdot;\theta)
\bigr\rangle_{\Hcal_{i}^{*},\Hcal_{i}}.
\end{equation}
Thus, the Gram matrix of a multi-output parametric class is the weighted sum
of the Gram matrices of its output components. When
$\Hcal_{i}=L^{2}(\Omega)$ and $\Hcal_{i}^{*}$ is identified with
$\Hcal_{i}$ through the Riesz map, the choice $T_{i,\bm{u}}=\mathrm{Id}$
recovers the standard weighted $L^{2}$-type Gram matrix used throughout
the paper.

We now specialize the framework to objectives of the form
\begin{equation*}
L(\theta)
=
E\bigl(
  \Phi(\cdot;\theta),
  \nabla_{\theta}\Phi(\cdot;\theta)
\bigr),
\end{equation*}
in which the loss depends on the parameter gradient
$\nabla_{\theta}\Phi(\cdot;\theta)$ rather than on
$\Phi(\cdot;\theta)$ alone. This amounts to the choice
\begin{equation}
\label{eq:jetchoice}
m=N+1,
\quad
u_{1}(\cdot;\theta)=\Phi(\cdot;\theta),
\quad
u_{r+1}(\cdot;\theta)
=
\partial_{\theta_{r}}\Phi(\cdot;\theta),
\quad
r=1,\dots,N,
\end{equation}
with $\Hcal_{i}=L^{2}(\Omega)$ for $i=1,\dots,N+1$. Substituting
\eqref{eq:jetchoice} into \eqref{eq:gramdecomp} gives
\begin{equation}
\label{eq:gramjet}
G(\theta)
=
\omega_{1}G^{[1]}(\theta)
+
\sum_{r=1}^{N}\omega_{r+1}G^{[r+1]}(\theta),
\end{equation}
where
\begin{align*}
G^{[1]}(\theta)_{ab}
&=
\bigl\langle
  T_{1,\Pcal(\theta)}
  \partial_{\theta_{a}}\Phi(\cdot;\theta),
  \partial_{\theta_{b}}\Phi(\cdot;\theta)
\bigr\rangle_{\Hcal_{1}^{*},\Hcal_{1}},
\\
G^{[r+1]}(\theta)_{ab}
&=
\bigl\langle
  T_{r+1,\Pcal(\theta)}
  \partial_{\theta_{a}}\partial_{\theta_{r}}\Phi(\cdot;\theta),
  \partial_{\theta_{b}}\partial_{\theta_{r}}\Phi(\cdot;\theta)
\bigr\rangle_{\Hcal_{r+1}^{*},\Hcal_{r+1}},
\quad
r=1,\dots,N.
\end{align*}
In particular,
if every $T_{i,\Pcal(\theta)}$ is the identity under the Riesz
identification, then
\begin{equation*}
G^{[1]}(\theta)_{ab}
=
\int_{\Omega}
\partial_{\theta_{a}}\Phi(\bm{x};\theta)\,
\partial_{\theta_{b}}\Phi(\bm{x};\theta)
\,\td\bm{x},
\end{equation*}
whereas each remaining block involves \emph{second} derivatives of the
parametrization,
\begin{equation*}
G^{[r+1]}(\theta)_{ab}
=
\int_{\Omega}
\partial_{\theta_{a}}\partial_{\theta_{r}}\Phi(\bm{x};\theta)\,
\partial_{\theta_{b}}\partial_{\theta_{r}}\Phi(\bm{x};\theta)
\,\td\bm{x},
\quad
r=1,\dots,N,
\end{equation*}
since the tangent vector of the component
$u_{r+1}=\partial_{\theta_{r}}\Phi(\cdot;\theta)$ is
\begin{equation*}
\partial_{\theta_{a}}u_{r+1}
=
\partial_{\theta_{a}}\partial_{\theta_{r}}\Phi(\cdot;\theta).
\end{equation*}

\begin{remark}[Formal nature of the function-space problem]
\label{rem:formal}
In the general setting, the components $u_{1},\dots,u_{m}$ need not satisfy
any additional coupling beyond sharing the parameter $\theta$, and
\eqref{eq:minE} is a well-defined problem on $\Hcal$. Under the
specialization \eqref{eq:jetchoice}, however, the components are rigidly
coupled through
\begin{equation*}
u_{r+1}=\partial_{\theta_{r}}u_{1},
\quad
r=1,\dots,N,
\end{equation*}
so the feasible set is determined by $u_{1}$ alone. The formulation
\eqref{eq:minE}--\eqref{eq:fsiter} is then merely formal; its role is to
generate, through the discretization procedure
\eqref{eq:lsq}--\eqref{eq:gramdecomp}, the desired metric structure in
parameter space.
\end{remark}

\begin{remark}[Truncation to a first-order update]
\label{rem:truncation}
The full update \eqref{eq:update} with the Gram matrix \eqref{eq:gramjet}
requires evaluating second-order parameter derivatives and solving an
$N\times N$ linear system, which is computationally demanding. In
Algorithm~\ref{alg:GN_ini}, we therefore discard all derivative blocks
$G^{[r+1]}$, $r=1,\dots,N$, and retain only the first-order block,
arriving at
\begin{equation}
\label{eq:firstorder}
\theta^{(n+1)}
=
\theta^{(n)}
-\eta_{n}
\bigl(
  \omega_{1}G^{[1]}(\theta^{(n)})+\mu I
\bigr)^{-1}
\nabla L(\theta^{(n)}),
\end{equation}
with a regularization parameter $\mu>0$. In the notation of Algorithm~\ref{alg:GN_ini}, $\mu$ corresponds to $\lambda_2$. If $\omega_{1}=1$, this reduces to the unweighted first-order update. Formally, the term $\mu I$ can be interpreted as a simple isotropic surrogate for the truncated higher-order contribution and, when $G^{[1]}(\theta^{(n)})$ is positive semidefinite,
ensures invertibility in the spirit of the Levenberg--Marquardt modification. Strictly speaking, \eqref{eq:firstorder} is no longer the natural gradient; it should rather be interpreted as a \emph{natural-gradient-type preconditioned} descent, in which $G^{[1]}(\theta^{(n)})$ corrects the redundancy and scale imbalance of the parametrization while remaining computationally tractable.
\end{remark}

\section{Defect-guided initialization with line search}\label{app:ini}

Following Section~\ref{app:framework}, we use the Gram matrix $G(\theta_k)$ to compute both update directions.

\begin{algorithm}
\caption{Defect-guided initialization with line search}
\label{alg:GN_ini}
\begin{algorithmic}[1]
\REQUIRE Initial guess $\theta_0$, tolerance $\varepsilon>0$, weight $c\geq 0$, maximum number of iterations $K$, and direction regularization parameters $\lambda_1,\lambda_2$
\STATE $k\leftarrow 0$
\REPEAT
    \STATE Compute $G(\theta_k)$ and, if the defect term is active, the regularized tangent velocity $\gamma_k$ from \eqref{eq:gamma_hat}.
    \STATE Compute $d_k^{(1)}$ from the gradient of the initial-data fitting loss by solving a Gram system regularized by $\lambda_1 I$.
    \STATE Compute $d_k^{(2)}$ from the sum of the active regularization terms using $\lambda_2 I$. Hold $\gamma_k$ fixed when differentiating $\mathcal{L}(\theta_k,\gamma_k)$.
    \STATE If $d_k^{(1)}=0$, return $\theta_k$. Project $d_k^{(2)}$ orthogonally to $d_k^{(1)}$, normalize each nonzero direction, and set $d_k=d_k^{(1)}+c\,d_k^{(2)}$.
    \STATE Select $\alpha_k$ by line search on the initial-data fitting loss and set $\theta_{k+1}=\theta_k+\alpha_k d_k$.
    \STATE $k\leftarrow k+1$
\UNTIL{$\|\theta_k-\theta_{k-1}\|<\varepsilon$ \OR $k\geq K$}
\RETURN $\theta_k$
\end{algorithmic}
\end{algorithm}

The regularization terms influence the search direction. Using the fitting loss to select the step length avoids recomputing the tangent velocity at each trial point.

\section{Proofs, numerical details, and supplementary numerical experiments for Section~\ref{subsec:low_rank_P}} \label{app:low_rank}

Consider the Poisson equation in \eqref{eq:Poi} and introduce the Fourier series of $g$
\begin{equation*}
    g(\bm{x})  = \sum_{\bm{k}\neq 0} \hat{g}(\bm{k})\exp(i\bm{k}\cdot \bm{x}),
\end{equation*}
and the Fourier method leads to 
\begin{equation}\label{eq:u}
    u(\bm{x}) = (-\Delta)^{-1} g = \sum_{\bm{k}\neq 0} \frac{1}{\|\bm{k}\|^2_{2}}\hat{g}(\bm{k})\exp(i\bm{k}\cdot \bm{x}),
\end{equation}
where $\|\bm{k}\|_{2}^{2} = \sum k_{i}^2$. Although the Fourier basis and the Fourier coefficients are separable, that is,
\begin{equation*}
    \exp(i\bm{k}\cdot \bm{x}) = \prod_{i=1}^{d} \exp(ik_ix_i), \quad
    \hat{g}(\bm{k}) = \sum_{j=1}^{p} \prod_{i=1}^{d} \frac{1}{2\pi}\int_{-\pi}^{\pi} g_{ij}(x_i) \exp(-ik_ix_i)\td x_i, 
\end{equation*}
the reciprocal multiplier $\|\bm{k}\|_2^{-2}$ does not factor across coordinates. For example, the tensor-product truncation
\begin{equation*}
  \sum_{\bm{k}\neq 0, \|\bm{k}\|_{\infty}\leq N} \frac{1}{\|\bm{k}\|^2_{2}}\hat{g}(\bm{k})\exp(i\bm{k}\cdot \bm{x}),
\end{equation*}
sums over $(2N+1)^d-1$ nonzero frequency indices, with up to $p$ source terms per index. This exemplifies the observation that ``the obvious (analytic) separated representation may be woefully inefficient'' \cite{BeylkinMohlenkamp2002}.

We list two practical ways of identifying the coefficients to fulfill the decay rate in \eqref{eq:error_rate}. Yarvin and Rokhlin \cite{YarvinRokhlin1998} developed a systematic approach to construct generalized Gaussian quadrature rules by exploiting the singular value decomposition of integral operators, and the approximation problem \eqref{eq:exp} is one of the examples. Sinc quadrature \cite{stenger2000summary,Stenger2011} is a more conventional alternative; it also converges exponentially, but is less optimal than Yarvin--Rokhlin. For a general framework for representing functions via sparse exponential sums, we refer the reader to \cite{beylkin2005approximation,beylkin2010revisited}.

For convenience in the subsequent discussion, we provide a brief review of DE-Sinc quadrature of the integral $\int_0^{\infty} e^{-xt} \td t$. We consider the following variable transformation \cite{okayama2025desinc},
\begin{equation}\label{eq:trans}
    t = \phi(\tau) = \ln\left(1+ \exp\left(\frac{\pi}{2} \sinh(\tau)\right)\right),
\end{equation}
where $\sinh$ denotes the hyperbolic sine function. The target integral becomes
\begin{equation*}
    \int_0^{\infty} e^{-xt} \td t = \int_{-\infty}^{\infty} \exp(-x\phi(\tau)) \phi'(\tau) \td \tau, \quad  \phi'(\tau) = \frac{\pi}{2}\cosh(\tau) \frac{\exp(\frac{\pi}{2}\sinh(\tau))}{1+ \exp(\frac{\pi}{2}\sinh(\tau))}.
\end{equation*}

The quadrature is of the form
\begin{equation}\label{eq:sinc}
x^{-1} =  \int_0^{\infty} e^{-xt} \td t \approx h \sum_{m=-M}^{M} \exp(-x\phi(mh))\phi'(mh),
\end{equation}
where $h = \ln(\pi M)/M$ is the step size, which leads to the approximation to $x^{-1}$ of the form in \eqref{eq:exp} with $k = 2M+1$,
\begin{equation}\label{eq:coef}
 \alpha_{\ell} = h\phi'((\ell - M-1)h), \quad \beta_{\ell} = \phi((\ell - M-1)h), \quad \ell = 1,\dots,2M+1.
\end{equation}

We construct a separated representation of the operator $(-\Delta)^{-1}$ on the finite Fourier space based on the sum of exponential functions.

\begin{proof}[Proof of Lemma~\ref{lem:2}]
Recall that, for any test function $g(\bm{x})$, $\exp(\beta_\ell \Delta)g(\bm{x})$ corresponds to the semigroup solution to the heat equation
\begin{equation*}
    \frac{\partial}{\partial t} u = \Delta u, \quad u(\bm{x}, 0) = g(\bm{x}), \quad \bm{x}\in \Omega,
\end{equation*}
at $t = \beta_{\ell}$. According to the method of separation of variables, we have
\begin{equation*}
    \sum_{\ell=1}^{k} \alpha_{\ell} \exp(\beta_\ell \Delta) \exp(i\bm{k}\cdot \bm{x}) =  \sum_{\ell=1}^{k}\alpha_{\ell}\exp(-\beta_{\ell}\|\bm{k}\|_{2}^2)\exp(i\bm{k}\cdot \bm{x}),
\end{equation*}
that is, for all $\bm{k}$ with $0<\|\bm{k}\|_{\infty}\leq N$,
\begin{equation*}
    \frac{\left\| \left[(-\Delta)^{-1} - \sum_{\ell = 1}^{k} \alpha_{\ell} \exp(\beta_\ell \Delta)\right] \exp(i\bm{k}\cdot \bm{x}) \right\|}{\|\exp(i\bm{k}\cdot \bm{x})\|} = \left| \frac{1}{\|\bm{k}\|_{2}^2} - \sum_{\ell=1}^{k}\alpha_{\ell}\exp(-\beta_{\ell}\|\bm{k}\|_{2}^2)\right|.
\end{equation*}
By taking $R = dN^2$ and $\epsilon$ as the error rate \eqref{eq:error_rate}, we have
\begin{equation*}
    \left\| x^{-1} -\sum_{\ell=1}^{k}\alpha_{\ell}\exp(-\beta_{\ell}x) \right\|_{L^{\infty}([1,dN^2])} \leq \epsilon \Rightarrow \left| \frac{1}{\|\bm{k}\|_{2}^2} - \sum_{\ell=1}^{k}\alpha_{\ell}\exp(-\beta_{\ell}\|\bm{k}\|_{2}^2)\right|\leq \epsilon,
\end{equation*}
and we reach the prescribed accuracy with $k = O\bigl(\ln(dN^2)\cdot \ln(1/\epsilon)\bigr)$.
\end{proof}
Unlike the non-separable reciprocal of eigenvalues in \eqref{eq:u}, the coefficients in the semigroup solution $\exp(-\beta_{\ell}\|\bm{k}\|_{2}^2)$ are separable.

\begin{proof}[Proof of Theorem~\ref{prop:1}] Without loss of generality, we assume $\|g\|_{L^2}=1$. Given $0<\epsilon<1$ and the positive integer $N$, we introduce the truncated Fourier series $g_{N}$ and the truncated solution $u_{N}$,
\begin{equation*}
    g_{N}(\bm{x}) =  \sum_{\bm{k}\neq 0, \|\bm{k}\|_{\infty}\leq N} \hat{g}(\bm{k})\exp(i\bm{k}\cdot \bm{x}), \quad u_{N}: = (-\Delta)^{-1}g_{N},
\end{equation*}
and the corresponding separated solution with $g_{N}$ as the source term, i.e.,
\begin{equation*}
    \tilde{u}_{N}: = \sum_{\ell=1}^{k} \alpha_{\ell} \exp(\beta_\ell \Delta) g_{N}(\bm{x}).
\end{equation*}
We rewrite the error $u-\tilde{u}$ as
\begin{equation*}
    u-\tilde{u} = (u-u_{N}) + (u_{N} - \tilde{u}_{N}) + (\tilde{u}_{N} - \tilde{u}).
\end{equation*}
From the theory of the Fourier method, we know the first term has the decay rate $\|u - u_{N}\|_{L^2} = O(N^{-(s+2)})$. The norm of the second term is bounded by $\epsilon$ according to Lemma~\ref{lem:2}. 

For the third term, $\tilde u_N-\tilde u=s_k(-\Delta)(g_N-g)$, where $s_k$ is the same exponential sum as in the second term. Since $\alpha_\ell,\beta_\ell>0$, $s_k$ is positive and decreasing. The approximation bound at $x=1$ gives $s_k(1)\leq 1+\epsilon$. Every nonzero Fourier mode has eigenvalue at least $1$, so
\begin{equation*}
    \|\tilde u_N-\tilde u\|_{L^2}
    \leq s_k(1)\|g_N-g\|_{L^2}
    \leq (1+\epsilon)\|g_N-g\|_{L^2}
    = O(N^{-s}).
\end{equation*}
Combining the three estimates proves the claim.
\end{proof}
The separated construction allows each one-dimensional heat equation to be solved independently. For the periodic Vlasov--Poisson problem considered here, we use one-dimensional FFTs.

To benchmark the Poisson solver under periodic boundary conditions, we introduce the Poisson equation
\begin{equation}\label{eq:ben_Poieq}
    -\Delta u = f, \quad \int_{\Omega} f \td \bm{x} = 0, \quad \Omega = [0, L]^d,
\end{equation}
with periodic boundary condition and three families of variable-separated strictly charge-neutral source terms. All densities are built from the von Mises--type periodic Gibbs factors~\cite{MardiaJupp2000}
\[
F_{\kappa,m}(\theta)=\frac{\exp[\kappa\cos(m\theta)]}{I_0(\kappa)},
\quad
H_{\kappa,m}(\theta)=\frac{\sinh[\kappa\sin(m\theta)]}{I_0(\kappa)},
\]
where $I_0$ is the modified Bessel function of the first kind.  The angular coordinate is
\begin{equation*}
    \theta_j=2\pi x_j/L-\mu_j, \quad \mu_j=(0.31+0.67j)\bmod 2\pi, \quad j = 1,\dots,d,
\end{equation*}
with $L=4\pi$. 

\begin{itemize}
\item \emph{Gibbs cloud} ($p=2$).  A product of $d$ independent equilibrium clouds paired with a uniform neutralizing background:
\begin{equation}
f_A(\bm{x})=\epsilon\Biggl[\prod_{j=1}^{d}F_{1,1}(\theta_j)-1\Biggr].
\end{equation}
Each factor has unit mean, so the bracketed term integrates to zero and enforces exact charge neutrality.

\item \emph{Single-scale neutral dipole mixture} ($p=d$).  A superposition of $d$ equally weighted dipole terms in which one coordinate carries a zero-mean dipole factor $H_{1,1}$ while the remaining $d-1$ coordinates stay in the equilibrium state $F_{1,1}$:
\begin{equation}
f_B(\bm{x})=\frac{\epsilon}{d}\sum_{i=1}^{d} H_{1,1}(\theta_i)\prod_{j\neq i}F_{1,1}(\theta_j).
\end{equation}
The prefactor $1/d$ prevents the total perturbation from growing linearly with dimension.

\item \emph{Two-scale neutral dipole mixture} ($p=2d$).  A more challenging source that superposes macroscopic charge separation with a higher-frequency dipole component.  Using the mixture ratio $\eta=0.35$, we combine a primary family $(\kappa,m)=(1,1)$ with a secondary, higher-frequency family $(\kappa,m)=(1.5,2)$:
\begin{equation}
f_C(\bm{x})=\frac{\epsilon}{d}\sum_{i=1}^{d}\Biggl[(1-\eta)\,H_{1,1}(\theta_i)\prod_{j\neq i}F_{1,1}(\theta_j)
+\eta\,H_{1.5,2}(\theta_i)\prod_{j\neq i}F_{1.5,2}(\theta_j)\Biggr].
\end{equation}
\end{itemize}
The perturbation amplitude is $10^{-2}$. All three sources satisfy the compatibility condition $\int_{\Omega}f\td \bm{x} = 0$ exactly. 

\begin{figure}
    \centering
    \includegraphics[width=\linewidth]{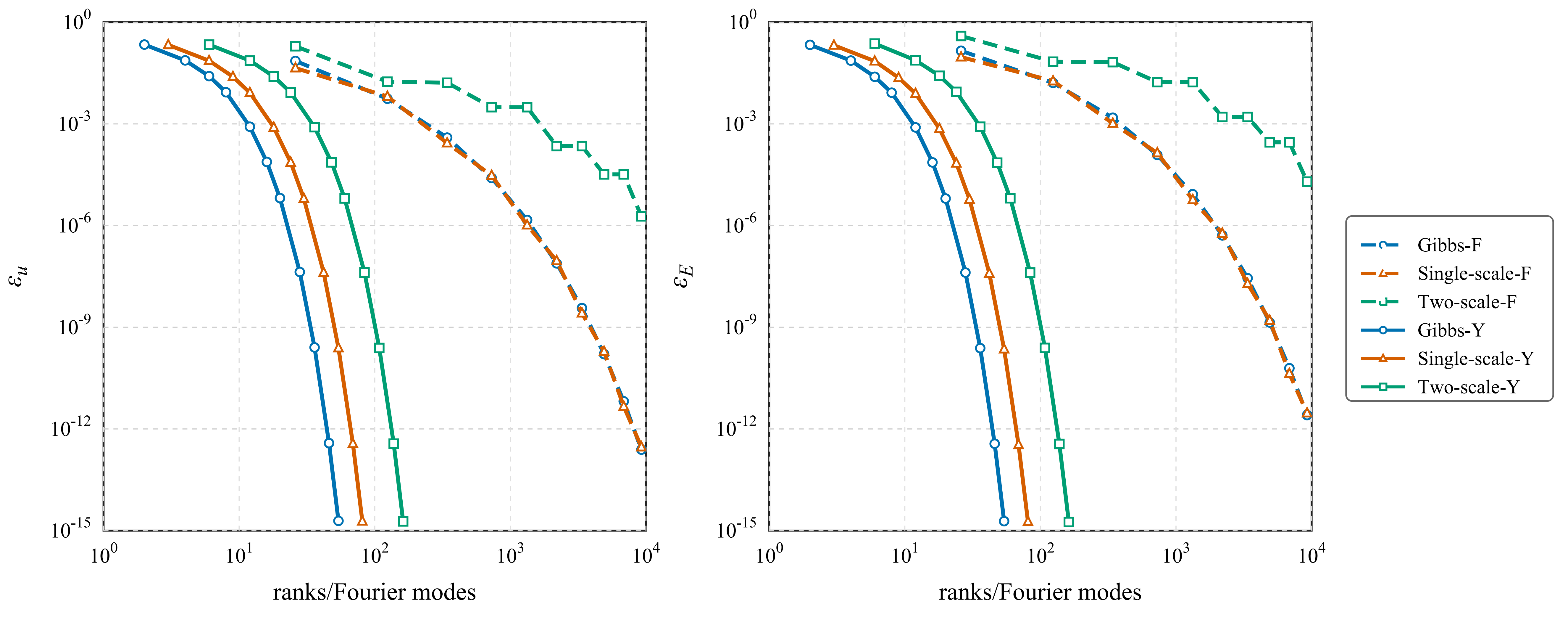}
    \caption{The relative $L^2$-errors of the solution $\epsilon_{u}$ (left) and the electric field $\epsilon_{E}$ (right). At matched accuracy, the separated term count for the Yarvin method (Y) is much lower than the retained Fourier mode count (F). For the proposed method (Y) the x-axis is the rank of the separated representation; for the Fourier baseline (F) it is the total number of retained Fourier modes, excluding the zero mode.}
    \label{fig:Poisson_error}
\end{figure}

Given an approximate solution $u_{\mathrm{app}}$, we measure the relative $L^2$-errors of $u_{\mathrm{app}}$ and the corresponding electric field $E_{\mathrm{app}} = -\nabla u_{\mathrm{app}}$ via
\begin{equation*}
\epsilon_{u} = \frac{ \|u_{\mathrm{app}}-u_{\mathrm{ref}}\|_{L^2} }{ \|u_{\mathrm{ref}}\|_{L^2}}, \quad \epsilon_{E} = \frac{ \bigl\| | E_{\mathrm{app}}-E_{\mathrm{ref}} | \bigr\|_{L^2}}{ \bigl\| |E_{\mathrm{ref}}| \bigr\|_{L^2}},
\end{equation*}
where $u_{\mathrm{ref}}$ denotes the reference solution and $E_{\mathrm{ref}} = -\nabla u_{\mathrm{ref}}$. Both the reference solution and the errors are evaluated in the Fourier domain. Define the Fourier coefficients of the source $f$ in \eqref{eq:ben_Poieq} by
\begin{equation*}
    \hat{f}(\bm{k}) = \frac{1}{L^d} \int_{\Omega} f(\bm{x}) \exp\!\left(-i\frac{2\pi}{L}\bm{k}\cdot \bm{x}\right) \td \bm{x}, \quad \bm{k} = (k_1,k_2,\dots, k_{d})\in\mathbb{Z}^d,
\end{equation*}
where $\exp\!\left(-i\frac{2\pi}{L}\bm{k}\cdot \bm{x}\right)$ is an eigenfunction of $-\Delta$ satisfying
\begin{equation*}
    -\Delta \exp\!\left(-i\frac{2\pi}{L}\bm{k}\cdot \bm{x}\right) = \lambda_{\bm{k}} \exp\!\left(-i\frac{2\pi}{L}\bm{k}\cdot \bm{x}\right), \quad  \lambda_{\bm{k}} = \left( \frac{2\pi}{L} \right)^{2} \sum_{j=1}^{d} k_{j}^2.
\end{equation*}
For $\bm{k}\neq 0$, the Fourier coefficients of the reference solution are $\hat{u}_{\mathrm{ref}}(\bm{k}) = \hat{f}(\bm{k})/\lambda_{\bm{k}}$. We set $\hat{u}_{\mathrm{ref}}(\bm{0})=0$. Writing the approximated solution in Fourier space as $\hat{u}_{\mathrm{app}}(\bm{k}) = R_{\bm{k}}\hat{f}(\bm{k})$, Parseval's identity yields
\begin{equation*}
    \epsilon^2_{u} = \sum_{\bm{k} \neq 0} |\hat{f}(\bm{k})|^2 |R_{\bm{k}} - \lambda_{\bm{k}}^{-1}|^{2} \Big/ \sum_{\bm{k}\neq 0} |\hat{f}(\bm{k})|^2 \lambda_{\bm{k}}^{-2},
\end{equation*}
and
\begin{equation*}
\epsilon^2_{E} = \sum_{\bm{k} \neq 0} \lambda_{\bm{k}}|\hat{f}(\bm{k})|^2 |R_{\bm{k}} - \lambda_{\bm{k}}^{-1}|^{2} \Big/ \sum_{\bm{k}\neq 0} |\hat{f}(\bm{k})|^2 \lambda_{\bm{k}}^{-1}.
\end{equation*}
In practice, the sums are truncated to $|k_{j}|\leq 40$; at this truncation level the neglected tail of the reference solution is at the level of double-precision round-off and does not affect the reported errors. By the generating-function representation of modified Bessel functions, we have the following expansion for the Gibbs factors
\begin{equation*}
\exp(\kappa\cos(m\theta))=I_0(\kappa)+2\sum_{n=1}^{\infty}I_n(\kappa)\cos(nm\theta),
\end{equation*}
and 
\begin{equation*}
\sinh \bigl(\kappa\sin(m\theta)\bigr)=2\sum_{n=0}^{\infty}(-1)^n I_{2n+1}(\kappa)\sin \bigl((2n+1)m\theta\bigr).
\end{equation*}
Thus, the Fourier coefficients of the Gibbs factors $F_{\kappa, m}$ and $H_{\kappa, m}$ are given by
\[
\widehat F_{\kappa,m}(k)=
\begin{cases}
1, & k=0,\\[6pt]
\dfrac{I_{n}(\kappa)}{I_0(\kappa)}, & k=\pm nm,\quad n=1,2,3,\dots,\\[10pt]
0, & \text{otherwise},
\end{cases}
\]
and
\[
\widehat H_{\kappa,m}(k)=
\begin{cases}
\dfrac{i(-1)^{n+1}I_{2n+1}(\kappa)}{I_0(\kappa)}, & k=+(2n+1)m,\quad n=0,1,2,\dots,\\[12pt]
\dfrac{i(-1)^{n}I_{2n+1}(\kappa)}{I_0(\kappa)}, & k=-(2n+1)m,\quad n=0,1,2,\dots,\\[12pt]
0, & \text{otherwise},
\end{cases}
\]
respectively. The error plots in the three-dimensional case ($d=3$) are reported in Figure~\ref{fig:Poisson_error}.

\section{The variable-separated solution to elliptic problems} \label{app:elliptic}

We generalize the variable-separated solution of the Poisson equation introduced in Section~\ref{subsec:low_rank_P} to the following class of elliptic problems
\begin{equation}\label{eq:Ell}
    \mathcal{A} u := -\sum_{i=1}^{d} \frac{\partial}{\partial x_i}\left( a_i(x_i) \frac{\partial u}{\partial x_i} \right) = g, \quad  g(\bm{x}) = \sum_{j=1}^{p} \prod_{i=1}^{d} g_{ij}(x_i), \; \bm{x}\in \Omega = [0,1]^{d},
\end{equation}
equipped with component-wise boundary conditions: on each interval $[0, 1]$, we impose either periodic boundary conditions or homogeneous Dirichlet (resp., Neumann) boundary conditions. The coefficients satisfy the uniform ellipticity condition
\begin{equation*}
    0 < c_0 \leq a_i(x_i) \leq c_1 < +\infty, \quad a_i \in C^{1}([0,1]), \quad i = 1, \dots, d.
\end{equation*}
We emphasize that each $a_i$ depends only on the single variable $x_i$. When a Dirichlet boundary condition is imposed on at least one component, $\mathcal{A}$ is positive definite; in the purely periodic/Neumann case (each coordinate has either periodic or homogeneous Neumann boundary conditions), $\mathcal{A}$ is positive semi-definite with kernel $\spa\{1\}$, and we impose the compatibility condition $\int_\Omega g \td \bm{x} = 0$ and work on the mean-zero subspace, exactly as in the Poisson case.

We write $\mathcal{A} = \sum_{i=1}^{d} \mathcal{A}_i$, where
\begin{equation*}
    \mathcal{A}_i u := -\frac{\partial}{\partial x_i}\left( a_i(x_i) \frac{\partial u}{\partial x_i} \right), \quad i = 1,\dots, d,
\end{equation*}
acts only on the $i$-th variable. Each $\mathcal{A}_i$ is a one-dimensional Sturm--Liouville operator. By the spectral theory of compact self-adjoint operators each $\mathcal{A}_i$ admits an orthonormal basis of eigenfunctions $\{\varphi^{(i)}_{n}\}_{n=1}^{\infty}$ of $L^2([0,1])$ with eigenvalues $0 \leq \lambda^{(i)}_{1} \leq \lambda^{(i)}_{2} \leq \cdots$, where $\lambda^{(i)}_1 = 0$ occurs only for periodic or Neumann boundary conditions. Moreover, the one-dimensional Weyl law \cite{LevitanSargsjan1991} gives
\begin{equation}\label{eq:weyl1d}
    \lambda_n^{(i)} \sim \left(\frac{n\pi}{\int_0^1 (a_{i}(x_i))^{-\frac{1}{2}}\, \td x_i}\right)^2\asymp n^2, \quad n\to\infty.
\end{equation}
Since the operators $\mathcal{A}_1, \dots, \mathcal{A}_d$ act on different variables, the product eigenfunctions
\begin{equation}\label{eq:prodbasis}
    \Phi_{\bm{k}}(\bm{x}) := \prod_{i=1}^{d} \varphi^{(i)}_{k_i}(x_i), \quad \bm{k} = (k_1, \dots, k_d),
\end{equation}
form an orthonormal basis of $L^2(\Omega)$, with eigenpairs
\begin{equation*}
    \mathcal{A} \Phi_{\bm{k}} = \Lambda_{\bm{k}} \Phi_{\bm{k}}, \quad \Lambda_{\bm{k}} := \sum_{i=1}^{d} \lambda^{(i)}_{k_i}.
\end{equation*}
This product basis plays the role of the Fourier basis $\exp(i\bm{k}\cdot\bm{x})$ in the Poisson problem: it is orthonormal, complete, and separable by construction. Consider the Hilbert space
\begin{equation*}
    \mathcal{H} := \begin{cases}
        &L^2(\Omega), \quad \text{a Dirichlet condition is imposed on some component}, \\
        &\big\{ g \in L^2(\Omega) : \int_\Omega g \td\bm{x} = 0 \big\}, \quad  \text{purely periodic/Neumann case},
    \end{cases}
\end{equation*}
on which $\mathcal{A}$ is positive definite with smallest eigenvalue $\lambda_{\min} > 0$, and the inverse $\mathcal{A}^{-1}: \mathcal{H} \to \mathcal{H}$ is a bounded, compact, self-adjoint operator. Introduce the finite spectral space
\begin{equation*}
    T_N := \spa \left\{ \Phi_{\bm{k}} : \|\bm{k}\|_{\infty} \leq N,\ \Lambda_{\bm{k}}>0 \right\},
\end{equation*}
which replaces the finite Fourier space in Lemma~\ref{lem:2}. By \eqref{eq:weyl1d}, the spectrum of $\mathcal{A}$ restricted to $T_N$ satisfies
\begin{equation}\label{eq:spec_range}
    \Lambda_{\bm{k}} = \sum_{i=1}^{d} \lambda^{(i)}_{k_i} \in \left[ \lambda_{\min}, \; d \lambda_{\max}(N) \right], \quad \lambda_{\max}(N) = O(N^2),
\end{equation}
that is, the spectral range on $T_N$ is contained in $[c, C d N^2]$ for universal constants $c, C > 0$.

The heat semigroup $e^{-t\mathcal{A}}$ factorizes
\begin{equation}\label{eq:semigroup_factor}
    e^{-t\mathcal{A}} = \prod_{i=1}^{d} e^{-t \mathcal{A}_i}, \quad e^{-t\mathcal{A}} \Phi_{\bm{k}} = \prod_{i=1}^{d} \left( e^{-t\lambda^{(i)}_{k_i}} \varphi^{(i)}_{k_i} \right),
\end{equation}
which is the analogue of $\exp(\beta_\ell \Delta)\exp(i\bm{k}\cdot\bm{x}) = \prod_i \exp(-\beta_\ell k_i^2)\exp(ik_ix_i)$ in the Poisson case.

\begin{lemma}[Generalization of Lemma~\ref{lem:2}]\label{lem:gen2}
Consider the uniformly elliptic operator $\mathcal{A}$ in \eqref{eq:Ell} restricted to the finite spectral space $T_N$. Then, for any $\epsilon > 0$, there exists a rank-$k$ separated representation of $\mathcal{A}^{-1}: T_N \to T_N$ satisfying
\begin{equation*}
    \left\| \mathcal{A}^{-1} - \sum_{\ell=1}^{k} \alpha_{\ell} e^{-\beta_\ell \mathcal{A}} \right\| \leq \epsilon,
\end{equation*}
where $\|\cdot\|$ denotes the operator norm on $T_N$, and the coefficients $(\alpha_\ell, \beta_\ell)$ are as in \eqref{eq:error_rate}. In particular, the separated representation does not suffer from the curse of dimensionality.
\end{lemma}
The proof is identical to that of Lemma~\ref{lem:2}: $\mathcal{A}$ and $e^{-\beta_\ell\mathcal{A}}$ are simultaneously diagonalized by the basis $\{\Phi_{\bm k}\}$ of \eqref{eq:prodbasis}, hence the operator norm on $T_N$ equals $\max_{\bm k}|\Lambda_{\bm k}^{-1}-\sum_{\ell=1}^{k}\alpha_\ell e^{-\beta_\ell\Lambda_{\bm k}}|$, which is bounded by the $L^{\infty}$ error of the exponential-sum approximation on the spectral range \eqref{eq:spec_range}.
We propose the following rank-$kp$ variable-separated representation for the solution of \eqref{eq:Ell}:
\begin{equation}\label{eq:gen_sep_sol}
    \tilde{u}(\bm{x}) := \sum_{\ell=1}^{k} \alpha_{\ell} e^{-\beta_\ell \mathcal{A}} g(\bm{x}) = \sum_{\ell=1}^{k} \alpha_{\ell} \sum_{j=1}^{p} \prod_{i=1}^{d} \tilde{u}_{ij}(x_i, \beta_\ell),
\end{equation}
where $\tilde{u}_{ij}(x_i, \cdot)$ solves the one-dimensional parabolic equation
\begin{equation*}
    \frac{\partial}{\partial t} \tilde{u}_{ij}(x_i, t) = \frac{\partial}{\partial x_i}\left( a_i(x_i) \frac{\partial}{\partial x_i} \tilde{u}_{ij}(x_i, t) \right), \quad \tilde{u}_{ij}(x_i, 0) = g_{ij}(x_i),
\end{equation*}
with the corresponding boundary condition. The factorization of the right-hand side of \eqref{eq:gen_sep_sol} follows from applying the semigroup factorization \eqref{eq:semigroup_factor} to the separated source term. We content ourselves with presenting this representation and do not pursue an error analysis for it.

\bibliographystyle{siamplain}
\bibliography{references}

%% file: ex_shared.tex
\usepackage{hyperref}       
\usepackage{url}            
\usepackage{booktabs}       
\usepackage{amsfonts, amsmath, mathtools}
\usepackage{nicefrac}       
\usepackage{microtype}      
\usepackage{cleveref}       
\usepackage{bm}
\usepackage{graphicx}
\usepackage{doi}
\usepackage{xcolor}
\usepackage{algorithm}
\usepackage{algorithmic}

\newsiamremark{remark}{Remark}
\newsiamremark{example}{Example}

\newcommand{\td}{\textrm{d}}
\newcommand{\spa}{\operatorname{span}}
\newcommand{\diag}{\operatorname{diag}}  
\newcommand{\vectorize}{\operatorname{vec}}
\newcommand{\col}{\mathrm{col}}
\newcommand{\rank}{\mathrm{rank}}       
\newcommand{\Range}{\mathcal{R}}

\headers{Tensor Methods for PDEs}{Kao et al.}

\title{Structure-exploiting dynamical tensor-parametric methods for evolutionary PDEs\thanks{This work was supported by the National Natural Science Foundation of China (No. 12225102, T2321001, and 12288101) and the National Key Research and Development Program of China  2024YFA0919500.}}

\author{
Tunan Kao\thanks{Beitai Zhenhuan (Beijing) Technology Co., Ltd., Beijing 100080, China (\email{kaotunan@baltamatica.com})}
\and
He Zhang\thanks{School of Mathematics and Computer Science, Wuhan Polytechnic University, Wuhan 430023, China
(\email{zhanghe\_research@163.com}).}
\and
Lei Zhang\thanks{Corresponding author. School of Mathematical Sciences, Beijing International Center for Mathematical Research, Center for Machine Learning Research, Center for Quantitative Biology, Peking University, Beijing 100871, China (\email{zhangl@math.pku.edu.cn}).}
\and
Shixue Zhang\thanks{School of Mathematical Sciences, Peking University, Beijing 100871, China (\email{zhangshixue@stu.pku.edu.cn}).}
}
